\documentclass[reqno]{amsart}

\usepackage{comment}
\usepackage{graphicx} 
\usepackage{amsmath}
\usepackage{amssymb}
\usepackage{mathrsfs}  
\usepackage{amsthm}
\usepackage{xcolor}
\usepackage{cite}
\usepackage[normalem]{ulem}
\usepackage{subfiles}
\usepackage{geometry}
\usepackage{float}
\usepackage{hyperref}
\usepackage{bbm}
\usepackage{nicefrac}

\newtheorem{theorem}{Theorem}[section]
\newtheorem{corollary}[theorem]{Corollary}
\newtheorem{lemma}[theorem]{Lemma}

\newtheorem{assumption}{Assumption}[section]
\newtheorem{claim}{Claim}

\newtheorem{proposition}[theorem]{Proposition}

\theoremstyle{definition}
\newtheorem{definition}[theorem]{Definition}
\newtheorem{example}[theorem]{Example}
\newtheorem{remark}[theorem]{Remark}
\newcommand{\floor}[1]{\lfloor#1 \rfloor}

\numberwithin{equation}{section}

\newcommand\R{{\mathbb{R}}}

\newcommand\N{{\mathbb{N}}}
\newcommand\Z{{\mathbb{Z}}}
\newcommand\Q{{\mathbb{Q}}}

\newcommand{\id}{{\mathbbm 1}}

\newcommand\cR{{\mathcal{R}}}

\DeclareMathOperator{\spa}{\mathrm{span}}
\DeclareMathOperator{\supp}{\mathrm{supp}}

\DeclareMathOperator{\dom}{\mathrm{dom}}
\DeclareMathOperator{\Tr}{\mathrm{Tr}}
\DeclareMathOperator{\DN}{\mathrm{DN}}
\DeclareMathOperator{\br}{\mathrm{br}}

\newcommand\rh{{\mathbf{h}}}

\newcommand\diam{{\rm{diam}}}
\newcommand\comb{{\rm{comb}}}

\newcommand*{\mailto}[1]{\href{mailto:#1}{\nolinkurl{#1}}}

\newcommand{\msc}[1]{\href{http://www.ams.org/msc/msc2010.html?t=&s=#1}{#1}}

\newcommand{\ack}{\section*{Acknowledgments}}

\newcommand{\Hm}[1]{\leavevmode{\marginpar{\tiny%
			$\hbox to 0mm{\hspace*{-0.5mm}$\leftarrow$\hss}%
			\vcenter{\vrule depth 0.1mm height 0.1mm width \the\marginparwidth}%
			\hbox to
			0mm{\hss$\rightarrow$\hspace*{-0.5mm}}$\\\relax\raggedright #1}}}

\title[Spectral estimates for DtN operators on the Royden boundary of infinite graphs]{Spectral estimates for Dirichlet-to-Neumann operators\\ on the Royden boundary of infinite graphs}

\author[N.\ Nicolussi]{Noema Nicolussi}
\address{Institute of Mathematics \\
University of Innsbruck\\
Technikerstraße 13\\
6020 Innsbruck\\
Austria}
\email{\mailto{noema.nicolussi@uibk.ac.at}}

\author[M.\ Puđa]{Miloš Puđa}
\address{Faculty of Mathematics and Physics\\ University of Ljubljana \\ Jadranska 19\\ 1000 Ljubljana\\ Slovenia} 
\email{\mailto{milos.pudja@fmf.uni-lj.si}}

\date{\today}

\begin{document}

\begin{abstract}
We establish spectral gap estimates for the Dirichlet--to--Neumann operator on the Royden boundary of infinite weighted graphs. On the one hand, we prove Cheeger--type estimates in terms of isoperimetric constants. On the other hand, we provide estimates in terms of resistance-based quantities. These bounds have analogs for finite graphs extending previously known results. As a key example, we consider symmetric infinite trees of finite total resistance.
\end{abstract}
\maketitle

{\scriptsize \tableofcontents}
\bibliographystyle{plain}

\section{Introduction}

In the recent years, the study of Dirichlet-to-Neumann (short: DtN) operators and their eigenvalues on graphs has attracted considerable attention, see e.g.~the overview in ~\cite[Chapter 6]{CGGS} and a selection of articles~\cite{CG, CGR, HanHua, HHW, HM, LinZhao2, P, SY , T2}. Naturally, this interest is partially motivated by the extensive progress on DtN operators in the continuous setting (see the surveys ~\cite{GP, CGGS} for an overview). Important early contributions were made by Hua--Huang--Wang~\cite{HHW} and Hassannezhad--Miclo~\cite{HM}, who independently established lower bounds for the first non-zero DtN eigenvalue on finite graphs in terms of certain isoperimetric (a.k.a. Cheeger) constants. Their bounds were inspired by similar results of Escobar and Jammes for manifolds~\cite{E,J} (note that higher eigenvalues are treated as well in~\cite{HM}). For infinite graphs, a Jammes--Cheeger estimate was also established by Hua--Huang--Wang in~\cite{HHW2}. Since then, spectral estimates for DtN operators have been actively investigated, e.g., by use of various geometric quantities~\cite{HKLMP, HMW, P, SY} and for specific classes of graphs such as subgraphs of Cayley graphs~\cite{HanHua, P2, T1, T2}, trees~\cite{HH, LinZhao} and planar graphs~\cite{LinZhao2}.

Let us stress that in all above works on graphs, the boundary $B$ supporting the DtN operator is simply a prescribed subset $B$ of vertices (sometimes chosen as the vertex boundary within an ambient graph). Whereas this approach of prescribing the boundary appears as the only possibility for finite graphs, infinite graphs also possess an “intrinsic” boundary capturing their geometry “at infinity”. In this paper, we develop the theory of the DtN operator in this direction.

More precisely, consider a countably infinite, connected graph with vertex set $X$, which is equipped with vertex weights $m(x) >0$, $x \in X$, and locally summable edge weights $b(x,y) >0$, $x \sim y$ (see Section~\ref{prelim:fin}). In fact, not one, but several different notions of intrinsic boundary are available for $(X,m,b)$: e.g., combinatorial graph ends (“Freudenthal compactification”)~\cite{W}, Poisson and Martin boundaries (“stochastic boundaries”)~\cite{W}, metric boundaries for various metrics~\cite{G11, GHKLW}, and ideal boundaries constructed by $C^\ast$--algebra techniques (Royden and Kuramochi boundaries~\cite{GHKLW, MY, S94}). Our focus is on the Royden boundary $\partial_R X$, which was originally defined in~\cite{Y87, KY} as a graph analog of a construction by Royden for Riemann surfaces~\cite{R53}. Let us stress that, if the edge weights satisfy
\begin{equation} \label{eq:1/bSummabilityInto}
    \sum_{\substack{x,y \in X\\ x \sim y}} \frac{1}{b(x,y)} < \infty,
\end{equation}
then it is known that the Royden boundary coincides with several other graph boundaries such as graph ends and certain metric boundaries (see~\cite{G11, GHKLW} and Lemma~\ref{lem:RoydenUnderSummability}). In physical terms,~\eqref{eq:1/bSummabilityInto} means that $(X,m,b)$, considered as an electrical network with edge resistances $\nicefrac{1}{b(x,y)}$, $x \sim y$, has finite total resistance. 

In~\cite{KLSS}, Keller--Lenz--Schmidt--Schwarz used the Royden boundary to describe Markovian realizations of the Laplacian on a transient infinite graph $(X,m,b)$. More precisely, the authors define a Dirichlet--to--Neumann form $q^{\DN}$ in $L^2(\partial_h X, \mu)$, where $\mu$ is a harmonic measure on a certain subset $\partial_h X \subset \partial_R X$,  and describe all Markovian realizations by specific Dirichlet forms in $L^2(\partial_h X, \mu)$ related to $q^{\DN}$. The non-negative, self-adjoint operator $\Lambda$ associated with $q^{\DN}$ corresponds to the DtN operator in this setting (strictly speaking, $m(X) < \infty$ is required for dense domain of $q^{\DN}$, but this can be fixed as in Section~\ref{ss:DefiDtNInfinite}). For Laplacians on Euclidean domains, an analogous description of Markovian realizations, which involves the classical DtN operator, was established in~\cite{Pos}.

The DtN operator $\Lambda$ is the main object of interest in our paper. To the best of our knowledge, this is the first work dedicated to this operator. Thus, we begin by establishing some basic structural properties of $\Lambda$. Our Theorem~\ref{thm:SpectralConvergence} further underlines its role as a graph analog of the DtN operator on manifolds. Namely, similar to manifolds~\cite{LP}, one can interpret $\Lambda$ as a limit of Neumann Laplacians on $X$, when the corresponding mass density concentrates on $\partial_h X$ (see also~\cite{HM} for similar results for finite graphs). Moreover, Proposition~\ref{prop:DiscreteSpectrum} shows that under certain finiteness assumptions on the geometry of $X$ (e.g., if~\eqref{eq:1/bSummabilityInto} holds), the spectrum of $\Lambda$ is purely discrete.

We then turn to the main goal of our paper, which is to prove spectral gap estimates for $\Lambda$. More precisely, $\sigma = 0$ is trivially a simple eigenvalue of $\Lambda$ and we develop bounds for the first variational eigenvalue $\sigma_1(X) > 0$.

We first establish spectral estimates in terms of isoperimetric constants. Combining ideas of~\cite{BKW} and~\cite{HHW, HM}, we introduce a suitable Cheeger constant $\alpha(X)$ and Jammes--Cheeger constant $\beta(X)$ in Section~\ref{ss:CheegerInfiniteGraphs}.  For a transient infinite graph $(X,m,b)$ with $m(X)< \infty$, we prove the Jammes--Cheeger-type estimate (Theorem~\ref{thm:JammesCheeger_infinite})
\[
\sigma_1(X) \ge \frac{1}{2} \alpha(X) \beta(X).
\]
In contrast to finite graphs~\cite{HHW, HM}, our isoperimetric constants additionally depend on a choice of intrinsic metric $\varrho$ for $(X,m,b)$. The notion of intrinsic metric is an established tool in analysis on infinite weighted graphs (cf.~\cite{K15} and \cite[Chapter 11]{KLW} for a sample of applications) and in particular has lead to a Cheeger estimate for the Laplacian~\cite{BKW}. Our Cheeger constant $\alpha(X)$ is a slight modification of the one in~\cite{BKW} considering $m(X) < \infty$. In Proposition~\ref{thm:EscobarCheeger_infinite}, we obtain a complementary upper bound for $\sigma_1(X)$ using a suitable Escobar--Cheeger constant.

Next to intrinsic metrics, the resistance metric $r \colon X \times X \to [0, \infty)$ plays an important role in the analysis of infinite weighted graphs and their Laplacians, see e.g.~\cite{GHKLW, LS, LSS}. Here, the distance $r(x,y)$ between $x,y \in X$ is defined as the resistance between $x$ and $y$ in the electrical network $X$. We refer to Section~\ref{ss:DifferentMetrics} for details. We prove that (Theorem~\ref{thm:Perrin_infinite} and Proposition~\ref{prop:3.15_infinite})
\begin{equation} \label{eq:LowerResistanceEstimateInfiniteGraphsIntro}
        \frac{1}{p(\partial_h X) \mathrm{diam}_r(\partial_h X)} \le \sigma_1(X) \le \frac{1} { r_c  (\partial_h X)},
        \end{equation}
        where $\mathrm{diam}_r(\partial_h X)$ is the diameter of $\partial_h X$ in the resistance metric $r$,
        \[
        p(\partial_h X) := \sup_{A \subset \partial_h X \mathrm{measurable}}\mu(A) \mu(A^c)
        \]
        and we introduce the complimentary resistance 
        \[ r_c  (\partial_h X) := \sup_{\substack{\varnothing\subsetneq A\subsetneq \partial_hX\\ A~\text{clopen}}} {\mu(A)\mu(A^c) r(A,A^c)}\]
        with $r(A, A^c)$ denoting the resistance between $A$ and $A^c := \partial_h X \setminus A$ (see Section~\ref{ss:ResistanceEstimateInfiniteGraphs}). Note that the resistance diameter also appears in a similar spectral gap estimate for Laplacians on graphs~\cite[Theorem 3.6]{LSS} (see also~\cite[Corollary 5.3]{LS}). Also, $r_c(\partial_h X)$ resembles the isocapacitary constant defined in~\cite{HMW} for finite graphs (motivated by work of Maz'ya for manifolds, e.g.~\cite{Mazya2, Mazya}), but leads to different bounds; see Remark~\ref{rem:isocapacity} for further discussion.

In the last part of our paper (see Section~\ref{sec:Trees}), we apply our estimates to weighted infinite trees $(X,m,b)$ satisfying both~\eqref{eq:1/bSummabilityInto} and certain symmetry properties. Notably, for this highly symmetrical model we can explicitly compute the spectrum, isoperimetric constants, and resistance-based invariants (see Theorem~\ref{thm:EigenvaluesTree} and Section~\ref{ss:SpectralEstimatesTrees}). In particular, the estimates in~\eqref{eq:LowerResistanceEstimateInfiniteGraphsIntro} turn out to be sharp for certain classes of trees (see Section~\ref{ss:ResistanceEstimateInfiniteGraphs} and Section~\ref{ss:SpectralEstimatesTrees}). For trees with constant branching and exponential weights, it is possible to analyze the eigenvalue counting function and we obtain Weyl--type bounds (Example~\ref {ex:FavoriteTree}). In some cases, the appearing exponent can be explained as the Sobolev regularity of functions in a certain trace space on the boundary (Remark~\ref{rem:WeylIndex}).

Although our main focus is on infinite graphs, the same proof ideas apply to DtN operators on finite graphs and produce analogous spectral bounds. These spectral estimates are of independent interest and allow to develop our theory as a natural generalization of the finite case, so we included them as well. We work out the proofs first for finite graphs, and then indicate necessary modifications for infinite graphs.
In particular, our Theorem~\ref{thm:JammesCheeger} provides a Jammes--Cheeger estimate for finite graphs using isoperimetric constants defined via intrinsic metrics. This is a generalization of the corresponding bounds in \cite{HHW, HM}, which are recovered by specific choices of weights and intrinsic metrics (see Section~\ref{sec:SpecEstFiniteGraphs}). A different generalization has also appeared recently in~\cite{HKLMP}.

\subsection*{Organization of the paper} Section~\ref{sec:Preliminaries} introduces basic notation for weighted graphs and the DtN operator on finite graphs. Section~\ref{sec:SpecEstFiniteGraphs} contains our spectral estimates for DtN operators on finite graphs. In Section~\ref{sec:DefDtNInfiniteGraphs}, we collect various facts about different boundaries for infinite graphs, and recall (and slightly modify) the definition of the DtN operator from~\cite{KLSS}. In Section~\ref{sec:DtNInfiniteGraphsBasics}, we establish basic properties of the operator, providing a sufficient criterion for discreteness of spectrum, and an interpretation as limit of Neumann Laplacians. In Section~\ref{sec:SpecEstInfiniteGraphs}, we prove our spectral estimates on infinite graphs. Finally, in Section~\ref{sec:Trees} we treat infinite symmetric trees as particular examples.

\subsection*{Notation}
We use “$\subset$” to indicate a subset $A$ of a set $B$ and “$\subsetneq$” for a proper subset.

$\#(A)$ denotes the number of elements of a finite set $A$. If the set $A$ is infinite, we set $\#(A) := +\infty$.

\section{Preliminaries} \label{sec:Preliminaries}
\subsection{Weighted graphs}\label{prelim:fin}
Let $X$ be a finite or countably infinite set. A function $ m\colon X\to(0,\infty)$ defines a measure of full support on $X$ in an obvious way, which we denote by $m$ as well. Consider a symmetric zero-diagonal function $b:X\times X\to[0,\infty)$. Then $b$ induces a graph structure on $X$ with adjacency relations $x\sim y$ for $x,y \in X$ exactly when $b(x,y)>0$. Note that the graph is simple in the sense that there are no loops or multiple edges. The {\em degree} $\deg(x)$ of a vertex $x \in X$ is the number of its neighboring vertices. We do allow that $\deg(x) = + \infty$.
 
 Given two neighboring vertices $x \sim y$, we write $e=xy=yx$ for their shared edge. The set of all edges is denoted by $E = \{e=xy|\, x, y \in X, \, x \sim y\}$.  For an edge $e=xy$, the quantity $b(x,y)=b(y,x)$ can be interpreted as a weight of $e$, whereas $m(x)$ corresponds to a weight of a vertex $x \in X$.

A {\em path} in $X$ of length $N \in \N$ is a sequence $x_0, x_1, \dots, x_N \subset X$ such that $x_{i} \sim x_{i+1} >0$ for all $i$. Throughout our paper, we impose the following assumption.
\begin{assumption} \label{assu:connected}
    The graph $X$ is {\em connected} (i.e., any two elements $x, y \in X$ can be connected by a path $x_0 = x \sim x_1 \sim \dots \sim x_N = y$) and the weight $b$ is {\em locally summable}, that is,
    \begin{equation} \label{eq:LocalSummability}
\sum_{y\in X} b(x,y) <\infty \qquad\text{for all $x \in X$}.
\end{equation}
\end{assumption}
Of course, if $X$ is finite, then local summability~\eqref{eq:LocalSummability} trivially holds. Altogether, we refer to the triple $(X,m,b)$ as a \emph{weighted graph}.

\subsection{Function spaces, energy and Laplacian on graphs} \label{ss:FunctionSpaces}
Let $(X,m,b)$ be a weighted graph. For any subset $A \subset X$, denote by $C(A)$ the space of real-valued functions $f\colon A \to\mathbb R$. Given a subset $A \subset X$ and two functions $f, g$ with values defined on $A$, we set
\[
(f,  g)_A  := \sum_{x \in A} f(x) g(x)m(x)
\]
whenever the sum is absolutely convergent. The pairing $(f,g)\mapsto (f,  g)_A$ turns the weighted $\ell^2$-space
\[
\ell^2(A,m) := \big \{f \in C(A) | \, \sum_{x \in A} f(x)^2 m(x) < \infty \big \}
\]
into a Hilbert space. The corresponding norm is denoted by $\|f\|_{A} := (f,f)_A^{\frac{1}{2}}$. If the set $A$ is finite, then we simply have $\ell^2(A,m) = C(A)$ as sets, and usually prefer the notation $C(A)$.

The {\em energy} of a function $f \in C(X)$ is the quantity
\[
Q(f) =  \sum_{e=xy \in E} b(x,y) (f(x)-f(y))^2 = \frac{1}{2} \sum_{\substack{x,y \in X}} b(x,y) (f(x)-f(y))^2.
\]
Clearly, we have $0 \le Q(f) \le +\infty$. The \emph{space of functions with finite energy} is denoted by
\[
\dom(Q) := \{f \in C(X)| \, Q(f) <+ \infty\}.
\]
Let $C_c(X) \subset C(X)$ denote the subspace of functions $f$ whose support $\supp(f) := \{x \in X | \, f(x) \neq 0 \}$ is finite. For infinite graphs, our assumption~\eqref{eq:LocalSummability} implies that $C_c(X) \subset \dom(Q)$. Of course, if the graph $X$ is finite, then $Q(f)< \infty$ for all $f \in C(X)$ and $\dom(Q) = C(X)$. We consider $Q \colon \dom(Q) \to [0, \infty)$ as the quadratic form of the bilinear form $Q \colon \dom(Q) \times \dom(Q) \to \R$ (denoted by the same letter) defined by
\[
Q(f,g) =  \sum_{e=xy \in E} b(x,y) (f(x)-f(y))(g(x)-g(y)), \qquad f,g \in \dom(Q).
\]

We denote by $\id_U$ the characteristic function of a set $U\subset X$ and for singleton sets $U=\{x\}$, we write $\id_x=\id_{\{x\}}$. Local summability~\eqref{eq:LocalSummability} ensures that $\id_x \in \dom(Q)$ for all $x \in X$.

We introduce the {\em formal Laplacian} $\Delta \colon \mathcal{F} \subset C(X) \to C(X)$ by defining $\Delta f$ as
\begin{align}\label{def:L}
(\Delta f) (x) :=  (\Delta_{m,b} f)(x) := \frac{1}{m(x)} \sum_{y \in X} b(x,y) (f(x)-f(y)), \qquad x \in X,
\end{align}
for functions $f$ in the domain
\[
\mathcal{F}= \Big\{f \in C(X)| \, \sum_{y \in X} b(x,y) |f(y)| < \infty \text{ for all $y \in X$}\Big\}.
\]
Of course, if $X$ is finite, then the Laplacian $\Delta$ is defined on all functions, that is, $\mathcal{F} = C(X)$.

A function $f \in \mathcal{F}$ is called {\em harmonic} if $\Delta f \equiv 0$. More generally, $f $ is {\em harmonic on some set $A \subset X$}, if $\Delta f \equiv 0$ on $A$.

The {\em (spectral-theoretic) Laplacian} $\rh = \rh(m,b)$ acting in the Hilbert space $\ell^2(X,m)$ is defined as follows. If $X$ is finite, then $\ell^2(X,m) = C(X)$ and we set $\rh := \Delta$. If $X$ is infinite, then we consider the quadratic form $Q^{(N)} \colon \dom(Q^{(N)}) \to [0, \infty)$ defined by
\[
\dom(Q^{(N)}) = \big \{f \in C(X)| \, Q(f) < \infty \text{ and } \sum_{x \in X} f(x)^2 m(x) < \infty \big \} = \dom(Q) \cap \ell^2(X,m)
\]
and $Q^{(N)}(f) := Q(f)$, $f \in \dom(Q^{(N)})$. The form $Q^{(N)}$ is a Dirichlet form in $\ell^2(X,m)$ and we define the Laplacian $\rh$ as the associated self-adjoint, densely defined operator. Note that $\rh$ is the analog of the Neumann Laplacian on domains.

\subsection{Metrics on graphs} \label{ss:DifferentMetrics} We will use the following types of metrics on a weighted graph $(X,m,b)$.

Let $\omega \colon X \times X \to [0, \infty)$ be a symmetric function. Then the pseudo-metric $\varrho_\omega \colon X \times X \to [0, \infty)$ defined by
\[
\varrho_\omega(x,y) := \inf_{x= x_0 \sim \dots \sim  x_N= y} \sum_{i=0}^{N-1} \omega(x_{i}, x_{i+1}), \qquad x, y \in X,
\]
where the infimum is taken over all paths $x_0 = x \sim x_1 \sim \dots \sim x_N = y$ from $x$ to $y$, is called a \emph{path metric} with {\em weight} $\omega$.

The following two path metrics are of particular importance for us: for $\omega \equiv 1$, we recover the classical {\em combinatorial metric} $\varrho_{\comb}$ on the graph $X$ (i.e., $\varrho_{\comb}(x,y)$ is the number of edges in a shortest path between $x$ and $y$). On the other hand, the path metric $\varrho_{\nicefrac{1}{b}}$ (i.e., $\omega(x,y) = \frac{1}{b(x,y)}$ for $x \sim y$) is sometimes called the {\em natural path metric} on $X$. It satisfies the Hölder condition
\begin{equation} \label{eq:HölderNaturalPathMetric}
|f(x) - f(y)| \le \varrho_{\nicefrac{1}{b}} (x,y)^{\frac{1}{2}} \, Q(f)^{\frac{1}{2}} 
\end{equation}
for all $f \in \dom(Q)$ and $x,y \in X$. Indeed, for every path $x= x_0 \sim \dots \sim x_N =y$, we have
\[
|f(x) - f(y)| \le \sum_{i=0}^{N-1} |f(x_i) - f(x_{i+1})| \le \Big(\sum_{i=0}^{N-1} \frac{1}{b(x_i, x_{i+1})} \Big)^{\frac{1}{2}}   \Big(\sum_{i=0}^{N-1} b(x_i, x_{i+1}) |f(x_i)- f(x_{i+1})|^2 \Big)^{\frac{1}{2}}.
\]

Another important metric is the {\em (effective) resistance} $r \colon X \times X \to [0, \infty)$ defined by
\[
r(x,y)=\sup\left\{\frac{|u(x)-u(y)|^2}{Q(u)} : u \in\dom(Q)\right\}, \qquad x,y \in X.
\]
Note that $r(x,y) < \infty$ by~\eqref{eq:HölderNaturalPathMetric}. It turns out that $r$ is indeed a metric on $X$. We refer to~\cite[Section 3]{JP} and \cite[Section 2]{K} for further details and information on $r$.

\begin{remark}\label{rem:PhysicalInterpretation} The resistance $r(x,y)$ admits the following physical interpretation. We think of a graph $(X,m,b)$ as an electrical network and of a weight $b(x,y)$, $ x \sim y$, as the \emph{conductance} of the edge $e=xy$, that is, the measure of how much electricity “flows” through the edge. The reciprocal $1/b(x,y)$ is then the \emph{resistance} of the edge $e=xy$. Given a function $u \colon X \to \R$, we interpret its values $u(x)$, $ x \in X$, as \emph{voltages} and the difference $u(x)-u(y)$ for $x \sim y$ as the \emph{voltage drop} between $x$ and $y$. Moreover, the quantity $I(x,y)=b(x,y) (u(x)-u(y))$, $x \sim y$, is called the \emph{current} from $x$ to $y$. This terminology is motivated with classical physics, as the current is the conductance multiplied by change in voltage; we refer to \cite{DS} for more about electrical networks.

The resistance $r(x,y)$ then corresponds to the voltage drop between $x$ and $y$ when one ampere of current is inserted to $X$ at $x$ and withdrawn at $y$ (see, e.g.,~\cite[Section 3]{JP}).
\end{remark}

By~\eqref{eq:HölderNaturalPathMetric}, the above metrics satisfy the following inequalities:
\begin{equation} \label{eq:ComparisonMetrics}
 r \le \varrho_{\nicefrac{1}{b}} \le \frac{1}{b_\ast(X)} \varrho_{\comb},
\end{equation}
where $b_\ast(X):=\inf_{x \sim y} b(x,y)$. Moreover, $r = \varrho_{\nicefrac{1}{b}}$ if $X$ is a tree (e.g.,~\cite[Lemma 3.52]{JP} and \cite[Lemma 8.1 and Theorem 3.19]{GHKLW}).

An \emph{intrinsic metric} on $(X,m,b)$ is a metric ${\varrho}\colon X \times X \to [0, \infty)$ that satisfies for every $x\in X$ that
\begin{equation} \label{eq:IntrinsicMetricCondition}
\sum_{y\sim x}b(x,y){\varrho}(x,y)^2\le m(x).
\end{equation}
(In fact, all of our results involving intrinsic metrics extend to pseudometrics ${\varrho}$ satisyfing~\eqref{eq:IntrinsicMetricCondition}.)

If a symmetric function $\omega\colon X \times X \to [0, \infty)$ is {\em intrinsic}, that is, this inequality holds with $\varrho(x,y)$ replaced by $\omega(x,y)$, then clearly the corresponding path metric $\varrho_{\omega}$ is intrinsic. For instance, the combinatorial metric $\varrho_{\comb}$ is intrinsic for the weights $m(x) = \deg(x)$ and $b(x,y) = 1$, $x \sim y$. We stress however that, in general, none of the metrics $\varrho_{\comb}$, $\varrho_{\nicefrac{1}{b}}$ and $r$ is intrinsic.

\subsection{The Dirichlet-to-Neumann operator on finite graphs}

In the following, let $(X,m,b)$ be a finite weighted graph. Fix a subset  $B  \subset X$. For every function  $f \in C(B)$, the \emph{Dirichlet problem} 
$$\begin{cases} u_f(x)=f(x), \quad x\in B, \\ \text{$u_f$ harmonic on $X \setminus B$},
\end{cases}$$
has a unique solution $u_f \in C(X)$, which is called the {\em harmonic extension of $f$ to $X$}. When there is no risk of confusion, we will sometimes abuse the notation and denote $u_f$ by $f$ as well. The {\em Dirichlet-to-Neumann operator} (short: {\em DtN operator})
\begin{eqnarray*}
\Lambda\colon && C(B) \to  C(B)
\end{eqnarray*}
on the graph $(X,m,b)$ with respect to $B$ is given by 
\[
(\Lambda f)(x) = \frac{1}{m(x)}\sum_{y \sim x} b(x,y)(u_f(x)-u_f(y)) = (\Delta u_f)(x), \qquad x \in B.
\]
Note that $(\Lambda f)(x)$ can be interpreted as an outer normal derivative of the harmonic extension at $x$.

Motivated by anologies with manifolds, in the above context we refer to the set $B$ as a {\em boundary set}, although it does not appear as a boundary in the topological sense.

The operator $\Lambda$ is self-adjoint in $\ell^2(B, m) = (C(B), (\cdot, \cdot)_B)$ and its quadratic form is given by
\[
(\Lambda f, g)_B = Q(u_f, u_g) =\sum_{e=xy \in E} b(x,y) (u_f(x)- u_f(y))(u_g(x)-u_g(y)), \qquad f,g \in C(B).
\]
This is standard and can be deduced from Green's formula
\begin{equation} \label{eq:GreenFormula}
Q(f,g) = \sum_{x \in X} (\Delta f)(x) g(x) m(x) = \sum_{x \in X} f(x) (\Delta g)(x) m(x), \qquad f,g \in C(X).
\end{equation}
Denote by $\sigma_0(X) \le \sigma_1(X) \le \dots \le\sigma_{|B|-1}(X)$  the eigenvalues of $\Lambda$ (counting multiplicities). Then $\sigma_0(X)= 0$ is a simple eigenvalue with the constant eigenfunction $f =\id_B$. By min-max principle,
\[
{\sigma_1}(X) = \min_{\substack{f \in C(B) \\ (f, \id_B)_B = 0}} \frac{Q(u_f)}{\|f\|_B^2}.
\]

We stress that the values of $m$ on the interior $X \setminus B$ play no role in the definition of $\Lambda$. In fact, $\Lambda$ even appears as a limit of Laplacians when the mass on $X \setminus B$ vanishes.
\begin{lemma}[{see~\cite[Proposition 3]{HM} and also~\cite[Theorem 4.1]{NN}}] \label{lem:ConvergenceEigenvaluesFiniteGraphs}
Let $(X,m,b)$ be a finite weighted graph, $B \subset X$ and $(m_i)_{i \in \N}$ a sequence of functions $m_i \colon X \to (0, \infty)$ with $\lim_{i \to \infty} m_i(x) = m(x) \id_B(x)$ for all $x \in X$. For every $i \in \N$, consider the Laplacian $\rh_i := \rh(m_i, b)$ on $(X,m_i,b)$ and its eigenvalues $\lambda_0(\rh_i) \le \lambda_1(\rh_i) \le \dots \le \lambda_{\#(X)-1}(\rh_i)$. Then
\[
\lim_{i \to \infty} \lambda_k(\rh_i) = \sigma_k(X) \qquad \text{ for all $0 \le k \le \#(B) -1$}
\]
and $\lim_{i \to \infty} \lambda_k(\rh_i) = + \infty$ for all $k \ge \#(B)$.
\end{lemma}
Note that an analogous convergence result holds for DtN operators on manifolds~\cite{LP}.

\section{Spectral estimates for the DtN operator on finite graphs} \label{sec:SpecEstFiniteGraphs}
Throughout this section, let $(X,m,b)$ be a finite weighted graph equipped with a boundary set $B \subset X$ and an intrinsic metric $\varrho \colon X \times X \to [0, \infty)$. We develop estimates for the first non-trivial eigenvalue $\sigma_1(X)$ of the DtN operator $\Lambda \colon C(B) \to C(B)$.

\subsection{Cheeger estimates}
We introduce two isoperimetric constants. Given a subset $A\subset X$, its \emph{(edge) boundary} is the set of outgoing edges
\begin{equation} \label{eq:EdgeBoundary}
\partial A := \{e=xy \in E |\,x\in A, y\in X\setminus A\} \subset E.
\end{equation}
Using the intrinsic metric~$\varrho$, we introduce a measure on the edge set $E$ by setting
\begin{equation} \label{eq:IntrinsicMetricEdgeMeasure}
    |F|_{\varrho}:=\sum_{{e=xy}\in F}b(x,y) {\varrho} (x,y), \qquad F\subset E.
\end{equation}
We define the \emph{Cheeger constant} of $(X,m,b)$ by
\[
\alpha(X) = \min_{\substack{A \subset X \\ m(A)\le\frac{1}{2}m(X)}} \frac{|\partial A|_{\varrho}}{m(A)}
\]
and the \emph{Jammes--Cheeger constant} of $(X,m,b)$ and $B$ by
\[
\beta(X)=\min_{\substack{A \subset X \\ m(A)\le\frac{1}{2}m(X)}} \frac{|\partial A|_{\varrho}}{m(A\cap B)}.
\]
It follows immediately that
\[
\alpha(X) \le \beta(X).
\]

Our first result is a Jammes--Cheeger-type lower bound for the first eigenvalue $\sigma_1(X)$ of $\Lambda$.
\begin{theorem}\label{thm:JammesCheeger}
Let $(X,m,b)$ be a finite weighted graph with boundary set $B \subset X$ and intrinsic metric $\varrho$. Then
\[
{\sigma_1}(X) \ge \frac12\alpha(X)\beta(X).
\]
\end{theorem}
The Jammes--Cheeger estimate in~\cite{HHW} is a special case of our estimate. Indeed, \cite{HHW} concerns the special case that $m(x) = \sum_{y \sim x} b(x,y)$ and \cite[Theorem 1.3]{HHW} is our estimate for the intrinsic metric $\varrho = \varrho_{\comb}$. Moreover, the Jammes--Cheeger estimate for $\sigma_1$ in \cite[Theorem 6]{HM} can be derived by slightly modifying our proof and also choosing the intrinsic metric $\varrho = \sqrt{a} \cdot \varrho_{\comb}$, where $a = \min_{x \in V} \frac{m(x)}{\sum_{y \sim x} b(x,y)}$.

We need the following co-area formulae on graphs (see~\cite{BKW}).

 \begin{lemma}[Co-Area Formulae] \label{lemma:CoArea}
 Let $g \in C(X)$ be a function with $g \ge 0$. For $t > 0$, consider the locus $D_t$ of points $x \in X$ where $g(x) > t$. Then
 $$\int_{0}^{\infty} m(D_t) dt = {\int_Xg\ dm}, \quad\int_{0}^{\infty} m(D_t \cap B) dt = {\int_Bg\ dm},$$
 and
     $$ \int_0^\infty |\partial D_t|_{\varrho} \ dt=\sum_{{e=xy}\in E}b(x,y) {\varrho} (x,y)|g(x)-g(y)|.$$
 \end{lemma}
\begin{proof}
The first two formulae are special cases of the well-known layer cake formula on measure spaces (e.g., \cite[Lemma I.4.1]{G}). The last one is the content of \cite[Lemma 3.4]{BKW}.
\end{proof}

We begin with the following auxiliary estimate.

\begin{lemma}
Let $f \in C(X)$ be a harmonically extended eigenfunction of $\Lambda$ with eigenvalue ${\sigma_1}(X)$. Define $f_+, f_- \in C(X)$ by $f_+(x) := \max\{f(x), 0\}$ and $f_-(x) := \min\{f(x), 0\}$, $x \in X$. Then
\[
\sigma_1(X)\ge \frac{Q(f_+)}{\|f_+\|_{B}^2}, \qquad \sigma_1(X) \ge\frac{Q(f_-)}{\|f_-\|_{B}^2}.
\]
\end{lemma}
\begin{proof}
We first express $\sigma_1(X)$ as
\begin{align*}
\sigma_1(X) = \frac{(\Lambda f, f_+)_B}{(f, f_+)_B} = \frac{Q(f, (f_+)_h )}{(f, f_+)_B} = \frac{Q(f, f_+)}{(f, f_+)_{B}}  = \frac{Q(f_+, f_+) + Q(f_-, f_+)  }{\|f_+\|_B^2},
\end{align*}
where the third equality follows from Green's formula~\eqref{eq:GreenFormula}. To obtain the first estimate, it remains to observe that the pairing $Q(f_+, f_-) = \sum_{e = xy} b(x,y)(f_+(x) - f_+(y)) (f_-(x) - f_-(y)) \ge 0$. Indeed, the contribution of an edge $e = xy$ is zero, whenever $f(x)$ and $f(y)$ have the same sign, and equals $-f(x) f(y) \ge 0$ otherwise. The second estimate follows by symmetry.
\end{proof}

After these preparations, we can prove our claim.

\begin{proof}[Proof of Theorem~\ref{thm:JammesCheeger}.]
Fix an eigenfunction $f \in C(X)$ for the eigenvalue $\sigma_1$ of $\Lambda$, harmonically extended to $X$. Denote ${X}^+$ the locus of points $x \in X$ where $f(x)>0$. By the above lemma,
$$
\sigma_1(X) \ge \frac{Q(f_+)}{\| f_+ \|_B^2} = \frac{\| f_+ \|_X^2 \, Q(f_+)}{\| f_+ \|_X^2 \, \| f_+ \|_B^2}.
$$
The intrinsic metric condition~\eqref{eq:IntrinsicMetricCondition} leads to the estimate
    \begin{eqnarray*} \|f_+\|_X^2&\ge& \sum_{x\in{X}^+}f_+^2(x)\left(\sum_{y\sim x}b(x,y){\varrho}(x,y)^2\right) \\ 
    &=& \sum_{{e=xy}\in E({X}^+,{X})}(f_+^2(x)+f_+^2(y))b(x,y) {\varrho}(x,y)^2 \\
    &\ge& \frac12 \sum_{{e=xy}\in E({X}^+,{X})}(f_+(x)+f_+(y))^2b(x,y){\varrho}(x,y)^2,
    \end{eqnarray*}
    where $E(X^+, X)$ is the set of edges between $X^+$ and $X$. The Cauchy--Schwarz inequality gives
    \begin{align*}
       2 \| f_+ \|_X^2 \, Q(f_+) &\ge  \sum_{\substack{{e=xy}\\ e \in E({X}^+,{X})}}(f_+(x)+f_+(y))^2b(x,y) {\varrho}(x,y)^2 \sum_{\substack{{e=xy}\\ e \in E({X}^+,{X})}}(f_+(x)-f_+(y))^2b(x,y) \\
        &\ge \left( \sum_{{e=xy}\in E({X}^+,{X})} |f_+^2(x)-f_+^2(y)|b(x,y) {\varrho}(x,y)\right)^2 \\
        &= \left( \sum_{{e=xy}\in E} |f_+^2(x)-f_+^2(y)|b(x,y) {\varrho}(x,y)\right)^2,
    \end{align*}
where the last equality holds since $f_+\equiv 0$ on $X \setminus X^+$. Thus, combining the above with the co-area formulae (Lemma~\ref{lemma:CoArea}) for $g = f_+^2$ and the definition of isoperimetric constants, we obtain
$$
\sigma_1(X) \ge \frac{1}{2} \frac{\big (\int_0^\infty |\partial D_t|_{\varrho} dt \big)^2}{\int_{0}^{\infty} m(D_t) dt \cdot\int_{0}^{\infty} m(D_t \cap B) dt} \ge \frac{\alpha\beta}2 \frac{\int_0^\infty m(D_t) dt\cdot \int_0^\infty m(D_t\cap B) dt}{\int_{0}^{\infty} m(D_t) dt\cdot\int_{0}^{\infty} m(D_t \cap B) dt} = \frac{\alpha \beta} 2
$$
under the additional assumption that $f$ satisfies $m({X}^+)\le\frac12m({X})$. Replacing $f$ by $-f$ in the remaining case, we complete the proof.

\end{proof}

\begin{remark}
The proof of Theorem~\ref{thm:JammesCheeger} follows the special case in \cite{HHW} and uses the intrinsic metric condition in the spirit of \cite[Lemma 3.5]{BKW}.
\end{remark}

The next example shows that $\sigma_1(X)$ cannot be bounded from above solely in terms of $\beta(X)$.

\begin{figure}[ht]
        \centering
        \includegraphics[width=0.33\linewidth]{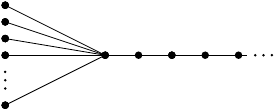}
        \caption{The broom graph.}
        \label{fig:flower}
    \end{figure}

\begin{example}
    Consider the combinatorial broom graph $X$ depicted in Figure~\ref{fig:flower}. That is, $X$ consists of $k$ bristle vertices $v_1, \dots, v_k$ and $n$ handle vertices $w_1, \dots, w_n$, which are joined by the adjacency relations $v_i\sim w_1$ for all $i \in \{1, \dots, k\}$, and $w_j\sim w_{j+1}$ for $j=1, \dots, n-1$. We endow $X$ with the weight $b(x,y) = 1$ on neighbors $x\sim y$, the vertex weight $m \equiv \deg$ and the combinatorial metric $\varrho = \varrho_{\comb}$, which is intrinsic.
    
    We calculate the spectrum of the DtN operator $\Lambda$ for the bristle set $B = \{v_1, \dots, v_k\}$. Take any (non-zero) test function $f \in C(B)$ which satisfies $\sum_{i=1}^kf(v_i)=0.$ One can check that the harmonic extension $u_f$ satisfies $u_f(w_j) = 0$ for all $j$. Consequently, the DtN operator satisfies
    \[
    (\Lambda f)(v_i) = \frac{1}{m(v_i)} b(v_i, w_1)(u_f(v_i) - u_f(w_1)) = f(v_i) \qquad \text{for all $i=1, \dots, k$}.
    \] 
    Thus, all such functions are eigenfunctions with eigenvalue $1$, so the spectrum consists of $\sigma_0(X) =0$ and the eigenvalue $\sigma_1(X) = \sigma_2(X) = \dots =\sigma_{k-1}(X) = 1$ of multiplicity $k-1$. 

    Now we show that the Jammes--Cheeger constant $\beta(X)$ can be made arbitrarily small by increasing $k$ and $n$.  Assume that $n \ge k+2$. Consider the set $A = B \cup \{w_1\}$. We have $m(A \cap B) = m(B) = k$ and $\partial A = w_1 w_2$ with $|\partial A|_{\varrho} =  1$, so
    \[ \beta(X) \le\frac{|\partial A|_{\varrho}}{m(A \cap B)} = \frac{1}{k}.\]
    A similar argument shows that $|\partial A'|_{\varrho}/m(A' \cap B) \ge 1/k$ for any set $A' \subsetneq X$, so $\beta(X) = 1/k$. Note that the assumption $n \ge k+2$ ensures that the set $A$ satisfies $m(A)\le\frac{1}{2}m(X)$. In particular, $\beta(X) \to 0$ as $k \to \infty$. Since $\sigma_1(X) = 1$ is constant, we see that $\sigma_1(X)$ cannot be bounded from above by any constant multiple of $\beta(X)$. 
\end{example}

On the other hand, we have the following simple upper estimate for $\sigma_1(X)$ using isoperimetric quotients. For an edge set $F \subset E$, set $b(F) := \sum_{e=xy \in F} b(x,y)$.

\begin{lemma} \label{lemma:UpperEstimateIsoperimetricQuotients}
Let $A$ be a subset of $X$. Then
\[
\sigma_1(X) \le \frac{m(B)}{m(B \setminus A)} \frac{b(\partial A)}{  m(B \cap A) } \le \frac{m(B) }{ \varrho_\ast(X) \, m(B \setminus A)  } \frac{ |\partial A|_\varrho }{  m(B \cap A) },
\]
where $\varrho_\ast(X) := \min_{x \sim y} \varrho(x,y)$.
\end{lemma}
\begin{proof}
Consider the test function $f\in C(B)$ given by $f = \id_{A\cap B} - c \id_B$, $c := m(A\cap B)/m(B)$, which we extend harmonically to $X$. Since, according to the Dirichlet principle, the harmonic extension has the least energy among all extensions, we obtain that
\[
Q(f) \le Q(\id_A - c \id_X) = Q(\id_A) = \sum_{xy \in E} b(x,y) (\id_A(x) - \id_A(y))^2 = \sum_{xy \in \partial A} b(x,y)=b(\partial A).
\]
On the other hand, $\|f\|_B^2 =m(B \cap A) \, m(B \setminus A)/m(B)$. Since $(f, \id_B)_B = 0$, the variational characterization implies that $\sigma_1 \le Q(f)/\|f\|_B^2$, and the result follows from $b(\partial A) \le |\partial A|_\varrho / \varrho_\ast (X)$.
\end{proof}

By Lemma~\ref{lemma:UpperEstimateIsoperimetricQuotients}, $\sigma_1(X)$ can be controlled by the Jammes--Cheeger constant $\beta(X)$ and ${\varrho}_\ast(X)$, if the minimizing set $A$ for $\beta(X)$ covers only a small portion of $B$, i.e., $s =m(B)/m(B \setminus A)$ is small. However, this is not the case in general.  For instance, in the above example of the broom graph, the chosen $A$ was minimizing for $\beta(X)$, but $s = k/0 = + \infty$.

Following the manifold case~\cite{E}, we introduce an \emph{Escobar--Cheeger constant} as
    \[\gamma(X) =\min_{\substack{A\subset X \\  m(A\cap B)\le \frac{1}{2}m(B)}}\frac{|\partial A|_{\varrho}}{m(A\cap B)}.\]
    Applying Lemma~\ref{lemma:UpperEstimateIsoperimetricQuotients}, we end up with the following upper bound.
    \begin{theorem}\label{thm:Cheeger_Escobar_finite} Let $(X,m,b)$ be a finite weighted graph with boundary set $B \subset X$ and intrinsic metric $\varrho$. Denote $\varrho_\ast(X) = \min_{x \sim y} \varrho(x,y)$. Then
        \[
 {\sigma_1}(X) \le  2 \frac{\gamma(X)}{\varrho_\ast(X)}.
    \]
    \end{theorem}
    Lower estimates for $\sigma_1(X)$ in terms of $\gamma(X)$ are a little more cumbersome (see~\cite{HHW} for a special case) and we do not develop this here.

\begin{remark} \label{rem:EscobarCheegerVariant}
By Lemma~\ref{lemma:UpperEstimateIsoperimetricQuotients}, Theorem~\ref{thm:Cheeger_Escobar_finite} can clearly be strengthened to $\sigma_1(X) \le 2 \widetilde{\gamma}(X)$, where 
\[
\widetilde{\gamma}(X) :=\min_{\substack{A\subset X \\  m(A\cap B)\le \frac{1}{2}m(B)}}\frac{b(\partial A)}{m(A\cap B)}.
\]
This estimate was obtained also in~\cite[Proposition 4.2]{HHW} and~\cite[Proposition 7]{HM}. However, the analog notion of $\widetilde{\gamma}(X)$ in the manifold case is unclear to us.
\end{remark}

\subsection{Estimates via resistance} \label{ss:ResistanceEstimatesFiniteGraphs}
Let $(X,m,b)$ be a finite weighted graph and $B \subset X$. If $\#(B) = 2$, that is, $B= \{x,y\}$ for two points $x,y \in X$, then it is not difficult to see that the eigenvalue $\sigma_1(X)$ can be expressed via the resistance $r(x,y)$ (see, e.g., \cite[Corollary 2.2]{HKLMP}):
\begin{equation} \label{eq:FormulaSteklovTwoBoundaryPoints}
\sigma_1(X)= \frac{m(B)}{m(x) m(y)} \frac{1}{r(x,y)}.
\end{equation}
If, additionally, $x$ and $y$ have equal mass $m(x) = m(y) = m(B)/2$, this simplifies to
\begin{equation} \label{eq:FormulaTrivialSteklovEigenvalue}
\sigma_1(X) = \frac{4}{m(B) r(x,y)}.
\end{equation}

In the following, we derive an upper and a lower bound for $\sigma_1(X)$ in terms of resistance-related quantities, which are motivated by~\eqref{eq:FormulaSteklovTwoBoundaryPoints}. In particular, both bounds are sharp and turn into equalities if $\#(B) = 2$.

Let \(\mathrm{diam}_r(B)=\max_{x,y\in B}r(x,y)\) denote the resistance diameter of $B$. Further set
\[ p(B) =\max_{A\subset B} m(A)\,m(B\setminus A).\]
We have $p(B) \le m(B)^2/4$ and equality holds exactly when $B$ admits an equimeasured bipartition,  that is, a partition $B = A \cup (B \setminus A)$ with $m(A) = m(B\setminus A)$.

\begin{theorem}\label{thm:Perrin}
  Let $(X,m,b)$ be a finite weighted graph and $B \subset X$. Then 
  \[
  \sigma_1(X) \ge \frac{m(B)}{p(B)\,\mathrm{diam}_r(B)}.
  \]
  In particular,
  \begin{equation} \label{eq:FiniteGraphsResistanceBoundsCoarse}
  \sigma_1(X) \ge \frac{4}{m(B)\,\mathrm{diam}_r(X)}.
  \end{equation}
\end{theorem}
\begin{remark}
By~\cite[Theorem 3.6]{LSS}, the first eigenvalue of the Laplacian $\rh$ on $(X,m,b)$ satisfies $\lambda_1(\rh) \ge 4/(m(X) \diam_r(X))$. Approximating $\Lambda$ by Laplacians as in Lemma~\ref{lem:ConvergenceEigenvaluesFiniteGraphs} leads to another proof of~\eqref{eq:FiniteGraphsResistanceBoundsCoarse}.

\end{remark}

Theorem~\ref{thm:Perrin} follows from the following simple lemma. Let $f$ be an eigenfunction for $\sigma_1(X)$ with $\|f\|_B =1$. Set $f_+=\max_{x\in B}f(x)$ and $f_-=\min_{x\in B}f(x).$ Observe that $f_+>0>f_-$, since $(f,\id_B)_B=\sum_{x\in B}f(x)m(x)=0$.

\begin{lemma}\label{lem:ResistanceEstimate} Notation as above,
    \[(f_+-f_-)^2\ge \frac{m(B)}{p(B)}.\]
\end{lemma}

\begin{proof}
    Let $B_+=\{x\in B| \,f(x)>0\}$ and $S=\sum_{x\in B_+}f(x)m(x).$ Then, by the properties of $f$, we have $-S= \sum_{x\in B\setminus B_+}f(x)m(x)$ and these equations imply that
    \[f_+\ge \frac{S}{m(B_+)}, \qquad -f_-\ge\frac{S}{m(B\setminus B_+)}.\] Hence \[f_+-f_-\ge S\left(\frac{1}{m(B_+)}+\frac{1}{m(B\setminus B_+)}\right)=S\frac{m(B)}{m(B_+)m(B\setminus B_+)}.\]
    Using again the properties of $f$, we obtain \begin{eqnarray*}
        1 &=& \sum_{x\in B}f(x)^2m(x) \\ &\le& f_+\sum_{x\in B_+}f(x)m(x) + f_-\sum_{x\in B\setminus B_+}f(x)m(x) \\ &=& f_+S-f_-S \\ &=& S(f_+-f_-).
    \end{eqnarray*} Together with the previous inequality we deduce
    \[(f_+-f_-)^2\ge\frac{m(B)}{m(B_+)m(B\setminus B_+)},\]
    and taking into account the definition of $p(B)$, we conclude the proof.
\end{proof}

\begin{proof}[Proof of Theorem~\ref{thm:Perrin}.]
Fix two points $x_+, x_- \in B$ such that $f(x_+) = f_+$ and $f(x_-) = f_-$. By definition of the resistance $r$,
\[
 \diam_r(B) \ge r(x_+,x_-)=\sup_{u}\frac{\left(u(x_+)-u(x_-)\right)^2}{Q(u)}
      \ge\frac{\left(u_f(x_+)-u_f(x_-)\right)^2}{Q(u_f)}
      =\frac{(f_+-f_-)^2}{\sigma_1(X)}.
\]
Combining with Lemma~\ref{lem:ResistanceEstimate}  and the bound \(p(B)\le m(B)^2/4\), we obtain the above estimates.
\end{proof}

Denote by $\diam_{\comb}(B) := \diam_{\varrho_{\comb}}(B) = \max_{x,y \in B}\varrho_{\comb}(x,y) $ the combinatorial diameter of $B$ (measured via combinatorial paths in $X$). Taking into account the relationship between $r$ and $\varrho_{\comb}$ in~\eqref{eq:ComparisonMetrics}, we immediately obtain the following weaker version of Theorem~\ref{thm:Perrin}. Recall that \(b_\ast(X) := \min_{x \sim y} b(x,y)\).

\begin{corollary} \label{cor:PerrinCombinatorial}
Let $(X,m,b)$ be a finite weighted graph and $B \subset X$. Then 
  \[
  \sigma_1(X) \ge \frac{m(B)}{p(B)} \frac{ b_\ast(X) }{ \diam_{\comb}(B) }.
  \]
\end{corollary}

\begin{remark} In the special case of trivial weights (\(b(x,y)=1\) for \(x\sim y\), \(m\equiv 1\)), the bound in Corollary~\ref{cor:PerrinCombinatorial} becomes precisely the estimate
  \[
  \sigma_1(X) \ge \frac{\#(B) }{\lfloor \#(B)/2\rfloor \lceil \#(B)/2\rceil\,\mathrm{diam}_{\comb}(B)}
  \]
  from~\cite[Theorem 2]{P}. However, Theorem~\ref{thm:Perrin} still provides a better bound due to~\eqref{eq:ComparisonMetrics}.
\end{remark}

We close this section with a corresponding upper bound for $\sigma_1$. For two disjoint, non-empty subsets $A_1, A_2 \subset X$, we define the \emph{resistance between $A_1$ and $A_2$} as
\[
r(A_1, A_2) := \sup \Big \{ \frac{4}{Q(u)}| \, u \in C(X) \text{ with } u \equiv 1 \text{ on $A_1$ and } u \equiv -1 \text{ on $A_2$} \Big \}.
\]
For two singleton sets $A_1 = \{x_1\}$ and $A_2 = \{x_2\}$, we recover the resistance $r(\{x_1\}, \{x_2\}) = r(x_1,x_2)$, which justifies the use of the same letter $r$. In general, if $x_1 \in A_1$ and $x_2 \in A_2$, then
\[
r(A_1, A_2) \le r(x_1, x_2).
\]
We call the quantity
\[
r_c(B)= \max_{\substack{\varnothing\subsetneq A\subsetneq B}} {m(A)m(B\setminus A) \, r(A,B \setminus A)} \]
the \textit{complementary resistance}. Since $r(A,B \setminus A) \le \diam_r(B)$, we have $r_c(B)\le p(B)\cdot\diam_r(B)$. 
 
\begin{proposition} \label{prop:UpperResistanceEstimate}
Let $(X,m,b)$ be a finite weighted graph and $B \subset X$. Then
\[
\sigma_1(X) \le \frac{m(B)}{ r_c (B) }.
\]
\end{proposition}

\begin{proof}
After normalization we may assume that $m(B) = 1$. Given a set $\varnothing \subsetneq A \subsetneq B$, let $u \in C(X)$ be the harmonic extension of $\id_A - \id_{B \setminus A} \in C(B)$. Then, by the Dirichlet principle, any other extension has larger energy and, thus, $u$ realizes the supremum in $r(A , B\setminus A)$.

Modifying $u$ to $w:= u - (u, \id_X)_B \id_X \in C(X)$, we get that $w$ is harmonic on $X\setminus B$ and $(w, \id_X)_B = 0$. Hence, by the variational characterization,
\[
\sigma_1(X) \le \frac{Q(w)}{\|w\|_B^2}.
\]
On the other hand, $Q(w) = Q(u) = 4/r(A, B \setminus A)$ and
\begin{align*}
\|w\|_B^2 &= \|u\|_B^2 - 2(u, \id_X)_B^2 + (u, \id_X)_B^2 \|\id _X\|_B^2 \\
&= \|u\|_B^2 - (u, \id_X)_B^2 \\
&= (m(A) + m(B \setminus A)) - (m(A)- m(B\setminus A))^2 \\
&= (m(A) + m(B \setminus A))^2 - (m(A)- m(B\setminus A))^2 = 4 m(A) m(B\setminus A),
\end{align*}
where we have used several times that $m(A) + m(B \setminus A) = m(B) = 1$. Taking the minimum over all $A \subset B$, we finish the proof.
\end{proof}

\begin{remark}
\label{rem:isocapacity}
Our resistance based estimates are close in spirit to the isocapacitary estimates developed in~\cite{HMW}. There, the authors introduce the {\em isocapacitary constant} $\alpha_S(X)$ as
\[
\alpha_S(X) = \min_{\substack{A_1, A_2 \subsetneq B \\ A_1 \cap A_2 = \varnothing }} \frac{1}{r(A_1, A_2) \min\{m(A_1), m(A_2)\}},
\]
and prove the bounds \cite[Theorem 1.5]{HMW}
\begin{equation} \label{eq:BoundsIsocapacity}
\frac18\,\alpha_S(X) \le \sigma_1(X) \le 2\,\alpha_S(X).
\end{equation}
The constants $\alpha_S(X)$ and $r_c(B)$ can be compared:
\begin{align*}
    \alpha_S(X) \le \min_{\substack{ A \subset B}} \frac{1}{r(A,B \setminus A) \min\{m(A), m(B \setminus A)\}} \le  \min_{\substack{ A \subset B}} \frac{m(B)}{r(A,B \setminus A) m(A) m(B \setminus A)} = \frac{m(B)}{ r_c (B)}.
\end{align*}
However, interestingly, the upper bounds in \eqref{eq:BoundsIsocapacity} and Proposition~\ref{prop:UpperResistanceEstimate}) do not compare in general. For a two point boundary $B = \{x,y\}$, our upper bound in Proposition~\ref{prop:UpperResistanceEstimate} is always sharp  whereas~\eqref{eq:BoundsIsocapacity} is only sharp for $m(x) = m(y)$. On the other hand, equality in the upper isocapacitary bound holds,  $\sigma_1(X) = 2 \alpha_S(X)$, exactly when there exists an eigenfunction $f$ which only takes values in $\{0, \pm1\}$~\cite[Proposition 5.3]{HMW}, whereas our estimate may be weaker.

Similarly, the lower bounds for \(\sigma_1(X)\) in \eqref{eq:BoundsIsocapacity} and Theorem~\ref{thm:Perrin} are incomparable. For \(B=\{x,y\}\), our lower bound is sharp, while the lower isocapacitary bound is never attained. Indeed,
\[
\frac{\sigma_1(X)}{\alpha_S(X)}
=\frac{m(B)}{\max\{m(x),m(y)\}}
> 1 > \frac{1}{8}.
\]

For an example where isocapacity gives a better bound, let \(X=K_N\) be the complete graph on \(N = 2m\) vertices, \(B=X\), with unit conductances and equal vertex masses \(1/N\). In this case, the DtN operator $\Lambda$ corresponds to the standard Laplace operator on $X$ (with vertex weight $1/N$) and has non-trivial eigenvalues
\[
\sigma_1(X) = \sigma_2(X) = \dots = \sigma_{N-1}(X) = N^2
\]
with common eigenspace $\{f \in C(X)| \sum_{x \in X} f(x) = 0\}$. Since $\Lambda$ has an eigenfunction taking only values in $\{0, \pm1\}$, we get $\alpha_S(X) = \sigma_1(X)/2 = N^2/2$ by~\cite[Proposition 5.3]{HMW}, so the lower estimate by isocapacity reads
\[
\sigma_1(X) \ge \frac{N^2}{16}.
\]
On the other hand, \(m(B)=1\), and $p(B) = \frac{1}{4}$ and $\diam_r(x,y)  = 2/N$. Thus, our estimate becomes
\[
\sigma_1(X) \ge 2N,\]
which is weaker than the isocapacitary estimate for $N>32$.
 \end{remark}


    \section{The DtN operator on infinite graphs}  \label{sec:DefDtNInfiniteGraphs}
    Throughout this section, let $(X,m,b)$ be an infinite weighted graph satisfying Assumption~\ref{assu:connected}. Following mainly \cite{KLSS, S94}, we recall the definition of the Royden boundary of $(X,m,b)$ and introduce the Dirichlet-to-Neumann operator on $(X,m,b)$.

    \subsection{Transience and the Royden decomposition}
    Consider the space $\dom(Q) \subset C(X)$ of functions with finite energy (see Section~\ref{ss:FunctionSpaces}).   
    Fix a vertex $o\in X$. Since $X$ is connected,
    $$\begin{array}{cc}
         \langle\cdot,\cdot\rangle_o\colon &\dom( Q)\times\dom(Q) \to \R\\
         & (f,g)  \mapsto  Q(f,g)+f(o)g(o)
    \end{array}$$ is an inner product on $\dom(Q)$ and induces a norm $\|\cdot\|_o^2 = \langle\cdot,\cdot\rangle_o$. It is easy to see that $(\dom(Q),\|\cdot\|_o)$ is a Hilbert space and that convergence in $(\dom(Q), \|\cdot\|_o)$ implies pointwise convergence (see~\eqref{eq:HölderNaturalPathMetric}). Moreover, different vertices $o \in X$ lead to equivalent norms $\|\cdot\|_o$ (again by ~\eqref{eq:HölderNaturalPathMetric}), so the precise choice of $o$ is irrelevant for our purposes.

    Let $\dom_0(Q) :=\overline{C_c(X)}^{\|   \cdot \|_o}$ denote the $\|\cdot\|_o$-closure of the space of finitely supported functions $C_c(X) \subset \dom(Q)$ (see Section~\ref{ss:FunctionSpaces}).

  Since $(X,m,b)$ is connected by Assumption~\ref{assu:connected}, in our setting the classical definitions of recurrence and transience read as follows.
    \begin{definition} 
        An infinite weighted graph $(X,m,b)$ is called \emph{recurrent}, if $1 \in \dom_0(Q)$, and \emph{transient} otherwise.
    \end{definition}

    \begin{remark}
    Clearly, transience of $(X,m,b)$ only depends on $b$ and not on $m$.
    \end{remark}
    
    On transient graphs, functions of finite energy admit the following {\em Royden decomposition}. 

    \begin{theorem}[{Royden decomposition; see~\cite[Theorem 3.69]{S94} and \cite[Proposition 5.1]{KLSW}}] \label{def:royden_decmop}
    Suppose the graph $(X,m,b)$ is transient. Then for all $f\in \mathrm{dom}(Q)$ there exists a unique $f_0\in \dom_0(Q)$ and a unique harmonic $f_h\in \mathrm{dom}( Q)$ such that $f=f_0+f_h$ and $Q(f)= Q(f_0)+ Q(f_h).$ Moreover, if $f$ is bounded, then so are the two summands $f_h$ and $f_0$.
    \end{theorem}

    \subsection{The Royden compactification and harmonic boundary}
    The Royden compactification of an infinite weighted graph $(X,m,b)$ was originally introduced by Yamasaki~\cite{Y87} and Kayano--Yamasaki~\cite{KY} as a graph analog of a construction for Riemann surfaces by Royden~\cite{R53}. We follow the exposition in~\cite{KLSS, S94}.

    \smallskip
    
    Vaguely speaking, the Royden compactification is an ideal boundary, constructed from the space $\dom(Q)\cap\ell^\infty(X)$ of bounded finite energy functions. We need the following properties.
    \begin{lemma}[see {\cite[Proposition 1.12]{KLSS} and~\cite[Theorem 6.2]{S94}}]\label{lem:PropertiesPrelimiaryRoydenAlgebra}
    Let $(X,m,b)$ be a weighted graph.
    \begin{itemize}
        \item [(i)] $\dom(Q)\cap\ell^\infty(X)$ is an algebra (with pointwise addition and multiplication).
        \item [(ii)] $\dom(Q)\cap\ell^\infty(X)$ is dense in $(\dom(Q), \|\cdot\|_o)$. More specifically, for every $f \in \dom(Q)$, the functions $f_n := (f\land n)\lor (-n)$, $n \in \N$, belong to $\dom(Q) \cap \ell^{\infty}(X)$ and satisfy $\|f-f_n\|_o \to 0$ for $n \to \infty$.
    \end{itemize}
    \end{lemma}

     Denote by $\mathcal{A}$ the uniform closure of $\dom(Q) \cap \ell^\infty(X)$ in $\ell^\infty(X)$. By construction, we have $\id_X \in\dom(Q) \cap \ell^\infty(X) \subset \mathcal{A}$. By Gelfand theory, the algebra $\mathcal{A}$ is isometrically isomorphic to $C(R)$ for a (unique up to a homeomorphism) compact Hausdorff space $R$. The following is true~\cite{GHKLW, KLSS, S94}: \begin{enumerate}
        \item[(1)] The set $X$ embeds as a dense open subset of $R$,
        \item[(2)] every function $f \in \dom(Q) \cap \ell^\infty(X)$ of finite energy extends to a continuous function on $R$ (we tacitly denote the extension by the same letter),
        \item[(3)] the algebra $\dom(Q) \cap \ell^\infty(X)$ separates points of $R$.
    \end{enumerate}
    Moreover, $R$ is the unique (up to homeomorphism) compact Hausdorff space satisfying (1)--(3).
    
    \begin{definition} The space $R$ constructed above is called the \emph{Royden compactification} of $X$. The \emph{Royden boundary} is defined as $\partial_R X := R \setminus X$.
    \end{definition}

    It turns out that the Royden boundary is often too large to work with. In applications to the Dirichlet problem it is useful to restrict to a part of the boundary: 

    \begin{definition}
    The {\em harmonic boundary} of an infinite weighted graph $(X,m,b)$ is
    \[
        \partial_h X = \{\zeta \in \partial_R X | \, f(\zeta) = 0 \text{ for all $f \in \dom_0(Q)\cap \ell^\infty(X)$}\}.
    \]
    \end{definition}

    Note that $\partial_h X$ is compact as a closed subset of $R$. Whereas the Royden boundary $\partial_R X$ is clearly always non-empty, it turns out that $\partial_h X \neq \varnothing$ exactly when $(X,m,b)$ is transient (see\cite[Proposition 5.4]{KLSW}). Replacing $\partial_R X$ with $\partial_hX$, we get the following useful properties:
    \begin{lemma}[{see~\cite[Corollary 6.8]{S94} and~\cite[Corollary 5.3]{KLSW}}] \label{lem:RoydenBoundaryUseful}
    Let $(X,m,b)$ be transient. Then
    \begin{itemize}
\item [(i)] $\mathrm{dom}_0(Q) \cap \ell^\infty(X)= \{f \in \mathrm{dom} (Q) \cap \ell^\infty(X)| \, f(\zeta) =0 \, \forall \zeta \in \partial_h X\}$ (“vanishing at infinity”)
\item [(ii)] $\sup_{x\in X}|f(x)|= \max_{\zeta\in\partial_h X}|f(\zeta)|$ for harmonic $f\in \mathrm{dom} (Q)\cap \ell^\infty(X)$ (“max.~principle”)
    \end{itemize}
    \end{lemma}

We stress that the harmonic boundary $\partial_h X$ can be a proper subset of $\partial_R X$ and, in particular, $X \cup \partial_h X$ need no longer be compact. Glueing together a recurrent and a transient graph on some vertex results in such a graph (see \cite[Section 2, Remark “Context of the definition”]{KLSW}). Graphs with $\partial_R X = \partial_h X$ are called {\em uniformly transient} and also enjoy a number of other properties~\cite{KLSW}.

\smallskip

The boundaries $\partial_R X$ and $\partial_h X$ are hard to describe even for simple examples and can have unexpected properties. For instance, for trivial weights $b \equiv1$, $m \equiv1$, the Royden boundary of the infinite path graph $\Z$ is uncountable, whereas for the Euclidean lattices $\Z^k$, $k \ge 3$, we have that $\partial_R \Z^k = \partial_h \Z^k$ and the boundary consists only of a single point~\cite{KLSW}. If $X$ is an infinite $d$-regular tree, $d \ge 3$, then $\partial_R X = \partial_h X$ and every infinite path starting at a fixed root vertex $o$ generates uncountably many boundary points~\cite[Example 6.37]{S94}.

\smallskip

    However, in some situations of interest, these boundaries can be identified with a rather well-studied space: the {\em space of ends of $X$}. For simplicity, we formulate the result for {\em locally finite} graphs, i.e., we require that $\deg(x) < \infty$ for all $x \in X$.
    
    A sequence of distinct vertices $(x_n)_n \subset X$ such that $x_{n}\sim x_{n+1}$ for all $n\in\N$ is called a \emph{ray}. Two rays $\cR_1,\cR_2$ are called \emph{equivalent} if there is a third ray containing infinitely many vertices of both $\cR_1$ and $\cR_2$. An equivalence class of rays is called a \emph{graph end of $X$} and the space of graph ends is denoted by $\partial_e X$. One of the main features of graph ends is that they provide a rather convenient way of compactifying a locally finite graph $X$, called the \emph{end (or Freudenthal) compactification} $|X| := X \cup \partial_e X$ of $X$ (see \cite[Section 21]{W}).

    We recall the following facts from~\cite{KLSW} and~\cite{GHKLW}.
    
    \begin{lemma}
    \label{lem:RoydenUnderSummability}
    Let $(X,m,b)$ be an infinite weighted graph such that
    \begin{equation} \label{eq:1/bSummability}
    \sum_{\substack{x,y \in X\\ x \sim y}} \frac{1}{b(x,y)} < \infty.
    \end{equation}
    Then $\partial_h X= \partial_R X$ and the Royden compactification $R = X \cup \partial_R X = X \cup \partial_h X$ is homeomorphic to the metric completion of $X$ with respect to the metric $\varrho_{\nicefrac{1}{b}}$.

    If, additionally, $X$ is locally finite, then the Royden compactification $R$ is also homeomorphic to the Freudenthal compactification  $|X| = X \cup \partial_e X$ of $X$, and we may identify $\partial_h X = \partial_R X = \partial_e X$.
    \end{lemma}
    \begin{proof}
    By~\cite[Corollary 4.22]{GHKLW}, $R$ and the metric completion of $X$ w.r.t.~$\varrho_{\nicefrac{1}{b}}$ are homeomorphic. Also, $(X,m,b)$ is uniformly transient in the sense of~\cite{KLSW}. Indeed, $X$ has finite $\varrho_{\nicefrac{1}{b}}$-diameter under the assumption~\eqref{eq:1/bSummability}, so~\eqref{eq:HölderNaturalPathMetric} implies the criterion in \cite[Theorem 2.1 (ii)]{KLSW}. Thus, $\partial_h X= \partial_R X$ by~\cite[Theorem 4.2]{KLSW}. The result for locally finite graphs is also stated in~\cite[Corollary 4.22]{GHKLW}.
    \end{proof}
    
    Lemma~\ref{lem:RoydenUnderSummability} can be extended to the non-locally finite case by replacing $|X|$ with the edge-end-compactification of $X$; see~\cite[Theorem 3.1]{G11} and \cite[Corollary 4.22]{GHKLW} for details.
    
    \begin{remark}
In terms of the physical interpretation in Remark~\ref{rem:PhysicalInterpretation}, the condition~\eqref{eq:1/bSummability} means {\em finite total resistance} of the electrical network.

    \end{remark}
    
    \subsection{The trace map and Dirichlet problem} \label{ss:TraceMapDtNProblemInfiniteGraphs}
    Let $(X,m,b)$ be a transient infinite weighted graph. Our goal is to introduce a suitable trace map, sending a function $f \in \dom(Q)$ to a function $\Tr(f)$ defined on the harmonic boundary $\partial_h X$. By the previous considerations, we can introduce the {\em preliminary trace map}
    \[ 
    T \colon \dom(Q) \cap \ell^\infty(X) \to C(\partial_h X), \quad f \mapsto f|_{\partial_h X}.
    \]
    Replacing $C(\partial_h X)$ by a suitable $L^2$-space, we can extend the trace map to all of $\dom(Q)$ and also obtain a Poisson formula (see~\cite[Proposition 2.1, Theorem 2.6 and Lemma 2.10]{KLSS}):
    
    \begin{theorem} \label{thm:HarmonicMeasures}
    Let $(X,m,b)$ be a transient infinite weighted graph. For every \(x\in X\), there exists a regular Borel measure \(\mu_x\) on \(\partial_h X\) with the following properties:
    \begin{itemize}
        \item [(i)] $\mu_x$ has mass $\mu_x(\partial_hX)= 1$.
        \item [(ii)] The preliminary trace map $T$ is $\|\cdot\|_o$--$\|\cdot\|_{L^2(\partial_h X, \mu_x)}$--continuous, that is, for some $C_{o,x}>0$,
    \begin{equation} \label{eq:ContinuityTraceMap}
        \|T(f)\|_{L^2(\partial_h X, \mu_x)} \le C_{o,x} \| f \|_o, \qquad f \in \dom(Q)\cap \ell^{\infty}(X).
    \end{equation}
    Since $\dom(Q) \cap \ell^\infty(X)$ is dense in $\dom(Q)$ (see Lemma~\ref{lem:PropertiesPrelimiaryRoydenAlgebra}), $T$ extends uniquely to a continuous operator
    \[ 
    \mathrm{Tr} \colon (\dom(Q) ,  \|\cdot\|_o) \to L^2(\partial_h X, \mu_x),
    \]
    which we call the {\em trace map}.
    \item [(iii)] Every harmonic function $h \in \dom(Q)$ satisfies the Poisson formula
    \[
    h(x) = \int_{\partial_h X} \Tr(h) \, d\mu_x.
    \]
    \item [(iv)] The kernel of the trace map is given by $\ker \mathrm{Tr} = {\dom_0(Q)}$.
    \item [(v)] For \(x,y\in X\), there exists a Borel measurable bounded function \(K_{x,y}\colon \partial_hX\to[0,\infty)\) with
    \begin{equation} \label{eq:EquivalenceOfHarmonicMeasures}
    \mu_x = K_{x,y}\,\mu_y.
    \end{equation}
    \end{itemize}
    Moreover, $\mu_x$ is the unique regular Borel measure satisfying the following weaker version of (iii): $h(x) = \int_{\partial_h X} h|_{\partial_h X} \, d\mu_x $ for all harmonic functions $h \in \dom(Q) \cap \ell^{\infty}(X)$.

    The measure \(\mu_x\) on $\partial_h X$ is called the {\em harmonic measure} at \(x\).
    \end{theorem}
    In the following, we equip the harmonic boundary $\partial_h X$ with a harmonic measure $\mu = \mu_z$ for some $z \in X$. By Theorem~\ref{thm:HarmonicMeasures}(v), we have $L^p(\partial_ hX,\mu_x)=L^p(\partial_hX,\mu_z)$ for every $x \in X$ and $p \ge 1$, so that the choice of $z \in X$ plays no role.

    \smallskip
    
    For a function $\varphi\in L^1(\partial_hX,\mu)$, its {\em harmonic extension} $H_\varphi \in C(X)$ is defined pointwise as $$H_\varphi(x)=\int_{\partial_hX}\varphi\ d\mu_x=\int_{\partial_hX}\varphi\ K_{x,z}d\mu, \qquad x \in X.$$

    \begin{example}\label{ex:harmonic_measures}
        Let us look at some examples of harmonic measures.
        \begin{itemize}
            \item [(i)] Let $X$ be an infinite $n$-star, that is, a graph consisting of a central vertex $v_0$ and $n$ infinite rays $P_1,\dots,P_n$ emanating from $v_0$. Each ray $P_i$ has vertices $v_0 = v_{i,0},  v_{i,1},v_{i,2},\dots$ with $v_{i,k} \sim v_{i,k+1}$ and weights $b_{i,k} := b(v_{i,k}, v_{i, k+1})>0$ for $k \in \N$.  

            Assume~\eqref{eq:1/bSummability} holds, that is, $R_i = \sum_{k=0}^{\infty} {1}/{b_{i,k}} < \infty$ for every $i = 1, \dots, n$. Then we can identify $\partial_h X$ with the space of graph ends, $\partial_h X \cong \partial_e X$, which consists of $n$ points $\zeta_1, \dots, \zeta_n$. Namely, every ray $P_i$ contributes exactly one graph end $\zeta_i$ to $\partial_h X$, which is the limit of the ray sequence $(v_{i,k})_k$. One can check that for every function $f \in \dom(Q)$, the limit $\lim_{k \to \infty} f(v_{i,k})$ exists (e.g., using~\eqref{eq:HölderNaturalPathMetric}) and coincides with $\Tr(f)(\zeta_i)$.

            The harmonic measure $\mu = \mu_{v_0}$ at the origin $v_0$ can be calculated as follows. For given boundary values $\varphi_i$, $i=1, \dots, n$, we seek a harmonic extension $f$ on $X$ satisfying
    \[
    \lim_{k\to\infty} f(v_{i,k}) = \varphi_i, \qquad i=1,\dots,n.
    \]
    On each ray $R_i$, harmonicity forces the current $b(i,k) (f(v_{i,k+1}) - f(v_{i,k})) =: I_i$ to be constant. It follows that $\varphi_i - f(v_0) = I_i R_i$. At the central vertex $v_0$, the condition $\Delta f(v_0)=0$ gives $\sum_{i=1}^n I_i = 0$. This means that
    \begin{equation} \label{eq:HarmonicExtensionStar1}
    f(v_0) = \frac{\sum_{i=1}^n \varphi_i / R_i}{\sum_{i=1}^n 1/R_i} = \frac{\sum_{i=1}^n c_i \varphi_i}{\sum_{i=1}^n c_i},
    \end{equation}
    where we set $c_i := 1/R_i$ for $i=1, \dots,n$. By harmonicity, the value at the $k$-th vertex $v_{i,k}$ on the ray $P_i$ is 
    \begin{equation} \label{eq:HarmonicExtensionStar2}    f(v_{i,k}) = f(v_0) + \frac{\varphi_i-f(v_0)}{R_i}\sum_{j=0}^{k-1}\frac{1}{b_{i,j}}.
    \end{equation}
    Taking into account the definition of $\mu_{v_0}$, we get
    \[
        \mu_{v_0}(\{\zeta_i\}) = \frac{c_i}{\sum_{j=1}^n c_j}, \qquad i=1, \dots,n.
    \]
    If the total resistances are symmetric, that is, $R_i = R_j$ for all $i,j$, then all ends have equal mass $\mu_{v_0}(\zeta_i) = \frac{1}{n}$ for all $i=1, \dots, n$.

    \item [(ii)] Let $X$ be an infinite weighted $d$-regular tree, $d \ge 3$, satisfying $\sum_{xy \in E} b(x,y)^{-1}<\infty$. By Lemma~\ref{lem:RoydenUnderSummability}, the harmonic boundary coincides with the space of ends. In this case, after choosing a root vertex $o \in X$, graph ends correspond bijectively to infinite paths $x_0 \sim x_1 \sim x_2 \dots$ starting at $x_0 = o$. Topologically, $\partial_h X$ is a Cantor set and in particular uncountable. Thus, any harmonic measure $\mu = \mu_x$ corresponds to a probability measure on a Cantor set.

        \end{itemize}
    \end{example}
The {\em Dirichlet problem} for functions in the trace image reads as follows: given $\varphi \in \Tr(\dom(Q))$ we seek a function $f \in \dom(Q)$ such that
    \begin{equation} \label{eq:StatementDirichletProblemInfiniteGraphs}
    \begin{cases} \Tr(f) = \varphi \\ \text{$f$ is harmonic on $X$}.
\end{cases}
    \end{equation}
    
    By \cite[Lemma 2.10]{KLSS}, the Dirichlet problem can be solved as follows:
    
    \begin{theorem}[Dirichlet problem] \label{thm:DirichletProblemInfiniteGraphs}
    Let $(X,m,b)$ be a transient infinite weighted graph and $\mu$ a harmonic measure on $\partial_h X$. Consider the Dirichlet problem~\eqref{eq:StatementDirichletProblemInfiniteGraphs} for some function $\varphi \in \Tr(\dom(Q))$.
    \begin{itemize}
        \item[(i)] The harmonic extension $H_\varphi$ is the unique solution of~\eqref{eq:StatementDirichletProblemInfiniteGraphs} (in particular, $H_\varphi \in \dom(Q)$).
        \item [(ii)] If $f \in \dom(Q)$ is a function with $\Tr(f) = \varphi$, then $H_\varphi = f_h$ for the harmonic part $f_h$ of $f$. Moreover, $Q(H_\varphi) \le Q(f)$ (“Dirichlet principle”).
    \end{itemize} 
    \end{theorem}
    \begin{proof}
    The claims follow from \cite[Lemma 2.10]{KLSS} and Royden decomposition (Theorem~\ref{def:royden_decmop}).
    \end{proof}
    Finally, let us also stress that, by construction, for a weighted graph $(X,m,b)$ the boundaries $\partial_R X$ and $\partial_h X$, as well as harmonic measures and trace maps only depend on $(X,b)$ and not on $m$.

    \subsection{The Dirichlet-to-Neumann operator} \label{ss:DefiDtNInfinite}
    Let $(X,m,b)$ be a transient infinite weighted graph and $\mu = \mu_z$ a harmonic measure on $\partial_h X$. We introduce the {\em Dirichlet-to-Neumann form} as the quadratic form $q \colon \dom(q) \to [0, \infty)$ in $L^2(\partial_h X, \mu)$ with domain
    \[
    \dom(q) = \Tr(\dom(Q))
    \]
    and
    \[
        q (\varphi) = Q(H_\varphi), \qquad \varphi \in \dom(q).
    \]

    \begin{lemma} \label{lem:BoundaryFormDirichletForm}
   The quadratic form $q$ is a closed, non-negative and densely defined quadratic form in $L^2(\partial_h X, \mu)$. Moreover, $q$ is a Dirichlet form (i.e., additionally $\psi \circ f  \in \dom(q)$ and $q(\psi \circ f) \le q(f)$ for every $f \in \dom(q)$ and normal contraction $\psi$).
    \end{lemma}
    
    Recall that a function $\psi \colon \R \to \R$ is called a normal contraction, if $|\psi(x) - \psi(y)| \le |x-y|$ for all $x, y \in \R$ and $\psi(0) = 0$.

    Lemma~\ref{lem:BoundaryFormDirichletForm} is essentially a special case of~\cite[Theorem 3.10]{KLSS}. Recalling the terminology there, the extended Neumann form $Q^{(N)}_e \colon \dom(Q^{(N)}_e) \to [0, \infty)$ has domain
    \[
        \dom(Q^{(N)}_e) = \{f \in C(X) | \, \exists (f_n)_n \subset \dom(Q^{(N)}) \text{ $Q$-Cauchy sequence with } f_n \to f  \text{ pointwise}\}
    \]
    and acts as $Q^{(N)}_e(f) = Q(f)$ for $f \in \dom(Q^{(N)}_e)$. It is clear that $\dom(Q^{(N)}_e) \subset \dom(Q)$. The quadratic form $q^{\DN}(\varphi) = Q(H_\varphi)$, $\varphi \in \dom(q^{\DN}) = \Tr(\dom(Q^{(N)}_e))$, is called the Dirichlet-to-Neumann form in~\cite{KLSS}.
        
    \begin{proof} Since $q$ depends only on $b$, in proving the statement we may alter the measure $m$ so that $m(X) < \infty$. By~\cite[Theorem 3.10]{KLSS}, in this case $q^{\DN}$ is a Dirichlet form in $L^2(\partial_h X, \mu)$. Thus, we only need to show that $q^{\DN} = q$, that is, $\dom(Q) = \dom(Q^{(N)}_e)$. By~\cite[Lemma 1.11]{KLSS}, we already know that $\dom(Q^{(N)}_e) \subset \dom(Q)$. To prove the remaining inclusion, by Lemma~\ref{lem:PropertiesPrelimiaryRoydenAlgebra}, for $f \in \dom(Q)$ we can find a sequence $(f_n)_n \subseteq \dom(Q) \subset \ell^{\infty}$ such that $\|f - f_n\|_o \to 0$ for $n \to \infty$. Since $m(X) < \infty$, every function $f_n$ belongs to $\dom(Q) \cap \ell^2(X,m) = \dom(Q^{(N)})$. Moreover, the convergence $f_n \to f$ in $(\dom(Q), \|\cdot\|_o)$ implies that $(f_n)_n$ is a $Q$--Cauchy sequence and $f_n$ converges to $f$ pointwise. This shows that $f \in\dom(Q^{N}_e)$.
    \end{proof}

    \begin{definition}
        The {\em Dirichlet-to-Neumann operator} (short: {\em DtN operator}) is the self-adjoint operator $\Lambda \colon \dom(\Lambda) \subseteq L^2(\partial_h X, \mu) \to L^2(\partial_h X, \mu)$ associated with the quadratic form $q$ in $L^2(\partial_h X, \mu)$.
    \end{definition}

    \begin{remark} Note the following facts concerning the definition of $\Lambda$:
    \begin{itemize}
        \item [(i)] The definition of the DtN operator $\Lambda$ and form $q(\varphi)=Q(H_\varphi)$ does not involve $m$.
        \item [(ii)] If $m(X) < \infty$, then $q^{\DN} = q$, so we may equivalently define $\Lambda$ as the non-negative self-adjoint operator associated with $q^{\DN}$. However, if $m(X) = + \infty$, then $q^{\DN}$ is not necessarily densely defined~\cite{KLSS}.
        \item [(iii)] The definition of $\Lambda$ is not canonical in the sense that it depends on the choice of the harmonic measure $\mu_x$. On the other hand, in the above construction we can clearly replace $\mu_x$ by any Borel measure $\mu$ on $\partial_h X$ of the form $\mu = f\cdot\mu_x$, where $f$ is a measurable density with $1/c \le f \le c$ for some $c>0$, and obtain a corresponding DtN operator in $L^2(\partial_h X, \mu)$. By Theorem~\ref{thm:HarmonicMeasures}, the class of such measures $\mu$ is then independent of $\mu_x$. Moreover, all our subsequent results generalize to this setting.
    \end{itemize}
    \end{remark}

    \begin{example}\label{rem:alignment_star_graph}
    We calculate the quadratic form $q$ and DtN operator $\Lambda$ for the infinite $n$-star graph $X$ from Example~\ref{ex:harmonic_measures} (i). Notation as there, for any harmonic measure $\mu = \mu_z$, $z \in X$, we have $L^2(\partial_h X, \mu) = \R^{\partial_h X}$. Given a function $\varphi$ on $\partial_h X\cong \{\zeta_1, \dots, \zeta_n\}$, with values $\varphi_i := \varphi(\zeta_i)$ for $i=1, \dots, n$, its harmonic extension $H_\varphi$ is the function $f$ given by~\eqref{eq:HarmonicExtensionStar1} and~\eqref{eq:HarmonicExtensionStar2}. It is straightforward to calculate
    \[
        q(\varphi) = Q(H_\varphi) = Q(f) = \sum_{i=1}^n \frac{(\varphi_i-f(v_0))^2}{R_i} = \sum_{i=1}^n c_i \varphi_i^2 - \frac{1}{\sum_{i=1}^n c_i}\left(\sum_{i=1}^n c_i \varphi_i\right)^2.
    \]
    This further simplifies to
    \begin{align*}
      q(\varphi) &= \sum_{i=1}^n \big (c_i - \frac{c_i^2}{\sum_{j=1}^n c_j} \big) \varphi_i^2 - \sum_{i=1}^n \sum_{j \neq i} \frac{c_i c_j}{\sum_{k=1}^n c_k} \varphi_i \varphi_j \\
      & = \frac{1}{\sum_{k=1}^n c_k} \sum_{i=1}^n \sum_{i \neq j} c_i c_j (\varphi_i^2 - \varphi_i \varphi_j) \\
      &= \frac{1}{2 \sum_{k=1}^n c_k} \sum_{i,j=1}^n c_i c_j (\varphi_i - \varphi_j)^2.
    \end{align*}
    It follows that for any harmonic measure $\mu = \mu_z$, the DtN operator $\Lambda \colon L^2(\partial_hX, \mu) \to L^2(\partial_hX, \mu) $ acts as
    \[
    (\Lambda \varphi)(\zeta_i) = \frac{1}{\mu(\{\zeta_i\})} \frac{1}{\sum_{k=1}^n c_k} \sum_{j \neq i} c_i c_j (\varphi(\zeta_i) - \varphi(\zeta_j)), \qquad i = 1, \dots, n.
    \]
    Note that $\Lambda$ effectively acts as a weighted discrete Laplacian $ \Lambda = \Delta_{\tilde b, \tilde m}$ on $\partial_h X$, where $\partial_h X = \{\zeta_1, \dots, \zeta_h\}$ is given the structure of a complete graph equipped with weights $\tilde b (\zeta_i, \zeta_j) = c_i c_j/\sum_k c_k$ and $\tilde m(\zeta)_i = \mu(\{\zeta_i\})$ for all $i, j = 1, \dots, n$, $i \neq j$. In the symmetric case, $R_i=R$ for all $i$, we get $\tilde b \equiv 1/(nR)$. For the harmonic measure $\mu = \mu_{v_0}$ at the center $v_0$, $\mu(\zeta_i) = 1/n$ for all $i$ by symmetry. The spectrum then consists of the simple eigenvalue $\sigma_0 = 0$ and the eigenvalue $\sigma_1 = \dots = \sigma_{n-1} = n/R$ of multiplicity $n-1$.
    \end{example}

    \begin{example}
    Whenever the boundary $\partial_h X$ is finite, the DtN operator effectively acts as a weighted discrete Laplacian $ \Lambda = \Delta_{\tilde b, \tilde m}$ on $\partial_h X$. That is, $\Lambda = \Delta_{\tilde b, \tilde m}$ (see~\eqref{def:L}) for $\tilde m(\zeta) = \mu(\{\zeta\})$, $\zeta \in \partial_h X$, and some symmetric zero-diagonal function $\tilde b \colon \partial_h X \times \partial_h X \to [0, \infty)$. Indeed, every regular Dirichlet form on a discrete space $X$ arises from a weighted graph Laplacian~\cite{KL12}.
    \end{example}


\section{Basic properties of the DtN operator on infinite graphs} \label{sec:DtNInfiniteGraphsBasics}
Throughout this section, let $(X,m,b)$ be a transient infinite weighted graph, $\mu = \mu_z$ a harmonic measure on $\partial_h X$ and $\Lambda \colon \dom(\Lambda) \subset L^2(\partial_h X, \mu) \to L^2(\partial_h X, \mu)$ the Dirichlet-to-Neumann operator.

We first provide a sufficient condition for $\Lambda$ to have purely discrete spectrum. We call an infinite weighted graph $(X,m,b)$ {\em canonically compactifiable} if it has finite resistance diameter, $\diam_r(X) = \sup_{x,y \in X} r(x,y)< \infty$. Such graphs were introduced in~\cite{GHKLW} as analogs of relatively bounded Euclidean domains. E.g., every graph $(X,m,b)$ satisfying~\eqref{eq:1/bSummability} or  $\diam_{\varrho_{\nicefrac{1}{b}}}(X)< \infty$ is canonically compactifiable by~\eqref{eq:ComparisonMetrics}. The property has several equivalent characterizations~\cite{GHKLW}. For instance, $(X,m,b)$ is canonically compactifiable if and only if $\dom(Q) \subset \ell^{\infty}(X)$. Let us also stress that every canonically compactifiable graph is uniformly transient, that is, $\partial_h X = \partial_R X$~\cite{KLSW}.

\begin{proposition} \label{prop:DiscreteSpectrum}
             Let $(X,m,b)$ be transient and canonically compactifiable. Then the Dirichlet-to-Neumann operator $\Lambda \colon \dom(\Lambda) \subset L^2(\partial_h X, \mu) \to L^2(\partial_h X, \mu)$ has purely discrete spectrum.
\end{proposition}
\begin{proof}
    Since $(X,m,b)$ is canonically compactifiable, we have $\dom(Q) \subset \ell^\infty(X)$. This means that
    \[
    \dom(\Lambda) \subset \dom(q) =  \Tr(\dom(Q)) = \Tr(\dom(Q) \cap \ell^\infty(X)) \subset C(\partial_h X) \subset L^\infty(\partial_h X).
    \]
    From the closed graph theorem we conclude that the resolvent map $(\Lambda + \lambda)^{-1}$, $\lambda >0$, is not only $L^2$-$L^2$-continuous, but also gives a continuous map $(\Lambda + \lambda)^{-1} \colon L^2(\partial_h X, \mu) \to L^\infty (\partial_h X, \mu)$. Since $\mu(\partial_h X) < \infty$, the canonical inclusion $\kappa \colon L^\infty(\partial_h X, \mu)  \hookrightarrow L^2(\partial_h X, \mu)$ is bounded. Thus, $(\Lambda + \lambda)^{-1}  = \kappa \circ (\Lambda + \lambda)^{-1} $ is a composition of bounded maps from $L^2(\partial_h X, \mu)$ to $L^\infty(\partial_h X, \mu)$ and $L^\infty(\partial_h X, \mu)$ to $L^2(\partial_h X, \mu)$. By the factorization principle (e.g.,~\cite{St94}), $(\Lambda + \lambda)^{-1}$ is Hilbert--Schmidt, so $\Lambda$ has purely discrete spectrum.
\end{proof}

\begin{remark} \label{rem:DiscreteSpectraNeumannLaplacian}

It was proved in~\cite[Theorem 5.1]{GHKLW} that the Laplacian $\rh$ on a canonically compactifiable infinite graph $(X,m,b)$ with $m(X)< \infty$ has purely discrete spectrum and the resolvents $(\rh + \lambda)^{-1}$, $\lambda>0$, and heat semigroup operators $e^{-t \rh}$, $t > 0$, are trace class. Slightly refining the above proof (see also~\cite[proof of Theorem 5.1]{GHKLW}), one can also show that in the situation of Proposition~\ref{prop:DiscreteSpectrum}, the resolvents  and heat semigroup operators of $\Lambda$ are trace class.
\end{remark}
\begin{remark}
Proposition \ref{prop:DiscreteSpectrum} can alternatively be proved as follows: by a result of Kigami (see ~\cite[Theorem 2.4.2]{K}), the self-adjoint operator associated with a resistance form \((\mathcal E,\mathcal F)\) on a space \(X\) with resistance metric \(\varrho\) has compact resolvent whenever \(\mu(X)<\infty\) and \(\int_X \varrho(p,p_*)\,d\mu<\infty\) for some \(p_*\in X\). Indeed, apply this with \(X=\partial_h X\), \(\mu\) the harmonic measure on \(\partial_h X\), \((\mathcal E,\mathcal F)=(q,\operatorname{dom}q)\) the DtN form, and \(\varrho=r\) the resistance metric on $\partial_h X$. Since the graph is canonically compactifiable, \(r(\zeta,\eta)\le \operatorname{diam}_r(X)<\infty\) for all \(\zeta,\eta\in\partial_h X\). Thus Kigami's criterion applies and yields that \(\Lambda\) has compact resolvent.
\end{remark}

Our next theorem allows to interpret $\Lambda$ as a limit of Laplacians for varying mass distributions concentrating at $\partial_h X$. We assume $\nicefrac{1}{b}$-summability~\eqref{eq:1/bSummability} (which implies canonical compactifiability by~\eqref{eq:ComparisonMetrics}). In particular, the DtN operator $\Lambda$ and the Laplacian $\tilde \rh = \rh(\tilde m, b)$ for every vertex weight $\tilde m \colon X \to (0, \infty)$ with finite total mass $\tilde m(X) < \infty$ have purely discrete spectra (see Proposition~\ref{prop:DiscreteSpectrum} and Remark~\ref{rem:DiscreteSpectraNeumannLaplacian}). We write the spectra $\sigma(\Lambda)$ and $\sigma(\tilde \rh)$ as infinite, increasing sequences $\sigma_0(X) \le \sigma_1(X) \le \dots$ and $\lambda_0(X, \tilde m) \le \lambda_1(X, \tilde m) \le \dots$ (of course, counting multiplicities).

In the following, given a measure $\nu$ on a subset $S$ of the Royden compactification $R$, we extend $\nu$ to a measure on $R$ by setting $\nu(A) = \nu(A \cap S)$ for all measurable $A \subset R$.

\begin{theorem} \label{thm:SpectralConvergence}
Let $(X,m,b)$ be an infinite weighted graph satisfying $\nicefrac{1}{b}$-summability~\eqref{eq:1/bSummability} and $\mu$ a harmonic measure on $\partial_h X$. Consider a sequence $(m_i)_{i \in \N}$ of probability measures on $X$ which satisfy $m_i(\{x\}) >0$ for all $x \in X$ and converge to $\mu$ in the weak-$\ast$ sense on $R$. Then
\begin{equation} \label{eq:SpectralConvergence}
\lim_{i \to \infty} \lambda_k(X, m_i) = \sigma_k(X)
\end{equation}
for all $k \le \#(\partial_h X)-1$ and $\lim_{i \to \infty} \lambda_k(X, m_i) = + \infty$ for all $k \ge \#(\partial_h X)$.
\end{theorem}
\begin{proof}
We denote by $\rh_i$, $i \in \N$, the Laplacian for the weighted graph $(X,m_i,b)$ and by $Q^{(N)}_i$ the corresponding quadratic form.
Fix $k \le \#(\partial_h X) -1$. We first prove that
\begin{equation} \label{eq:ConvSpectraProof1}
\limsup_{i \to \infty} \lambda_k(X, m_i) \le \sigma_k(X).
\end{equation}
Fix $\mu$-orthonormal eigenfunctions $\varphi_0, \dots, \varphi_k$ for the eigenvalues $\sigma_0(X), \dots, \sigma_k(X)$ of the DtN operator $\Lambda$. For every $l \in \{0, \dots, k\}$, the harmonic extension $f_l :=  H_{\varphi_l}$ belongs to $\dom(Q)$. By canonical compactifiability, $f_l \in \dom(Q) \cap \ell^\infty(X) \subset C(R)$ with $\varphi_l = \Tr(f_l)$. Since $m_i(X) < \infty$ and $f_l$ is bounded, $f_l$ lies in the form domain $\dom(Q^{(N)}_i)$ for all $i \in \N$. Since the functions $f_0, \dots, f_l$ are linearly independent, by the min-max principle,
\[
\lambda_k(X, m_i) \le \max_{f \in \spa\{f_0, \dots, f_k\}} \frac{Q(f)}{\|f \|_{\ell^2(X, m_i)}^2}.
\] 
On the other hand, using the weak-$\ast$ convergence $m_i \to \mu$ and that $f_0, \dots, f_l \in C(R)$, one readily verifies that for every fixed $\varepsilon >0$, the estimate $\|f\|_{\ell^2(X, m_i)}^2 \ge \|f\|_{L^2(\partial_h X, \mu)}^2/(1+\varepsilon)$ holds uniformly for all $f \in \spa\{f_0, \dots, f_k \}$ and $i$ large. Thus,
\[
 \frac{\limsup_{i \to \infty} \lambda_k(X, m_i)}{1+ \varepsilon}  \le \max_{f \in \spa\{f_0, \dots, f_k\}} \frac{Q(f)}{\|f \|_{L^2(\partial_h X, \mu)}^2} =  \max_{\varphi \in \spa\{\varphi_0, \dots, \varphi_k\}} \frac{Q(H_{\varphi})}{\|\varphi \|_{L^2(\partial_h X, \mu)}^2} =  \sigma_k(X).
\]
Since $\varepsilon >0$ was arbitrary, this proves~\eqref{eq:ConvSpectraProof1}.

In order to prove~\eqref{eq:SpectralConvergence}, it now suffices to show that, up to restricting to a subsequence,
\begin{equation} \label{eq:ConvSpectraProof2}
\sigma_k(X) \le \liminf_{i \to \infty} \lambda_k(X, m_i).
\end{equation}
For every $i \in \N$, let $f_{0,i}, \dots, f_{k,i}$ be $m_i$-orthonormal eigenfunctions for the first $k+1$ eigenvalues $\lambda_0(X, m_i), \dots, \lambda_k(X, m_i)$ of $H_i$. Then for every $l \in \{0, \dots, k\}$, the $l$-th eigenfunctions $f_{l,i}$, $i \in \N$, have uniformly bounded energies, since
\[
Q(f_{l,i}) = \lambda_l(X, m_i) \le \lambda_k(X, m_i) \le 2 \sigma_k(X) +1
\]
for all large $i$ by~\eqref{eq:ConvSpectraProof1}. The functions $f_{l,i}$ also extend continuously to the Royden compactification $R$, since $\dom(Q^{(N)}_i) \subset \dom(Q) = \dom(Q) \cap \ell^\infty(X) \subset C(R)$ by canonical compactifiability.  However, by $\nicefrac{1}{b}$-summability, $R$ coincides with the metric completion for the metric $\varrho_{\nicefrac{1}{b}}$ (see Lemma~\ref{lem:RoydenUnderSummability}). In particular, $\varrho_{\nicefrac{1}{b}}$ extends continuously to a metric on $R$ generating its topology, and the Hölder continuity~\eqref{eq:HölderNaturalPathMetric} still holds for $f_{l,i}$ and $x,y \in R$. In particular, by energy boundedness, the functions $f_{l,i}$, $i \in \N$, form an equicontinuous family. Moreover, we must have $|f_{l,i} (x_i)| \le 1$ for some $x_i \in X$ (otherwise $\int_X f_{l,i}^2 \, dm_i>1$). By~\eqref{eq:HölderNaturalPathMetric} and $\nicefrac{1}{b}$-summability, it follows that the eigenfunctions $f_{l,i}$, are uniformly bounded, $\sup_i \| f_{l,i} \|_{\infty, X} < \infty$.

By Arzel\'{a}--Ascoli theorem, up to restricting to a subsequence, we may assume that the functions $f_{l,i}$, $i \in \N$, converge uniformly on $R$ to a function $f_l \in C(R)$ for all $l \in \{0, \dots, k\}$. The limit function $f_l$ has finite energy, since Fatou's lemma implies
\[
Q(f_l) \le \liminf_{i \to \infty} Q(f_{l,i}) \le 2 \sigma_k(X) +1 <\infty.
\]
Consider the functions $\varphi_0, \dots, \varphi_l \in \dom(q)$ defined by $\varphi_l := \Tr(f_l ) = f_l |_{\partial_h X}$. Then they form an orthonormal family for the harmonic measure $\mu$. Indeed, for all $s,t \in \{0, \dots, k\}$, the weak-$\ast$ convergence $m_i \to \mu$ and uniform convergence $f_{s,i} \to f_i$ on $R$ implies that
\[
\int_{\partial_h X} \varphi_s \varphi_t \, d\mu = \int_{R} f_s f_t \, d\mu = \lim_{i \to \infty} \int_{X} f_{s,i} f_{t,i} \, dm_i
\]
which gives the claim upon recalling that $f_{0,i}, \dots, f_{k,i}$ are $m_i$-orthonormal for all $i$. Thus,
\[
\sigma_k(X) \le \max_{\varphi \in \spa\{\varphi_0, \dots, \varphi_k\}} \frac{q(\varphi)}{\|\varphi\|_{L^2(\partial_h X, \mu)}^2}
\]
by min-max principle. However, for every linear combination $\varphi = \sum_{l=0}^k \alpha_l \varphi_l$, setting $f = \sum_{l = 0}^k \alpha_l f_l$ and $f_i = \sum_{l = 0}^k \alpha_l f_{l,i}$, $i \in \N$, we obtain that
\[
\liminf_{i \to \infty} Q(f_i) \le \liminf_{i \to \infty} \lambda_k(X, m_i) \|f_i\|_{\ell^2(X, m_i)}^2 = \|f\|_{L^2(\partial_h X, \mu)}^2 \liminf_{i \to \infty} \lambda_k(X, m_i)
\]
where we used Dirichlet's principle (Theorem~\ref{thm:DirichletProblemInfiniteGraphs}) and Fatou's lemma. This finishes the proof of the convergence~\eqref{eq:SpectralConvergence}.

Suppose that, up to choosing a subsequence, we would have $\sup_i \lambda_k(X, m_i)< \infty$ for some $k \ge \#(\partial_h X)$. Using the same argument as in the proof of~\eqref{eq:ConvSpectraProof2}, we would obtain $\mu$-orthonormal functions $\varphi_0, \dots, \varphi_k$ in $L^2(\partial_h X, \mu)$. However, this contradicts $\dim(L^2(\partial_h X, \mu))\le \#(\partial_h X)$. In particular, we obtain the convergence $\lambda_k(X, m_i) \to + \infty$ for $k \ge \#(\partial_h X)$.
\end{proof}

 Finally, we ensure that every harmonic measure $\mu$ can indeed be approximated by measures $(m_i)_i$ as in Theorem~\ref{thm:SpectralConvergence}. Note also that $\nicefrac{1}{b}$-summability implies metrizability of $R$ by Lemma~\ref{lem:RoydenUnderSummability}.

\begin{lemma}\label{lem:weakStarApproximationNet}
Let \((X,m,b)\) be a transient infinite weighted graph and \(\mu\) a harmonic measure on \(\partial_h X\). Then there exists a net \((m_\alpha)_\alpha\) of probability measures on \(X\), with \(m_\alpha(\{x\}) > 0\) for all \(x\in X\), such that
\(
m_\alpha \to \mu\text{ in the weak-\(*\) sense on $R$}.
\)
If, in addition, \(R\) is metrizable, then the net may be chosen to be a sequence.
\end{lemma}

\begin{proof}
Let \(\mathcal A\) be the set of pairs \((F,\varepsilon)\), where \(F\subset C(R)\) is finite and \(\varepsilon>0\), ordered by
\[
(F,\varepsilon)\preceq(F',\varepsilon') \quad\Longleftrightarrow\quad F\subset F' \text{ and } \varepsilon'\le \varepsilon.
\]
Fix \((F,\varepsilon)\in\mathcal A\). For each \(x\in R\), choose an open neighborhood \(U_x\) of \(x\) such that
\[
|f(y)-f(z)|<\varepsilon \qquad \text{for all } y,z\in U_x \text{ and all } f\in F.
\]
By compactness of \(R\), the cover \(\{U_x\}_{x\in R}\) has a finite subcover \(U_1,\dots,U_N\). Since \(X \subset R\) is dense, we may choose \(x_i\in U_i\cap X\) for all $i$. Let \((\varphi_i)_{i=1}^N\) be a partition of unity subordinate to this subcover and define
\[
\nu_{F,\varepsilon} := \sum_{i=1}^N \big( \int_R \varphi_i \, d\mu \big) \,\delta_{x_i}.
\]
Then \(\nu_{F,\varepsilon}\) is a probability measure on \(X\). Moreover, for every \(f\in F\),
\[
\int_R f\,d\nu_{F,\varepsilon}
=
\sum_{i=1}^N \int_R \varphi_i f(x_i)\,d\mu,
\]
and hence
\[
\left|\int_R f\,d\nu_{F,\varepsilon}-\int_R f\,d\mu\right|
\le
\sum_{i=1}^N \int_{U_i} \varphi_i(y) |f(x_i)-f(y)|\,d\mu(y)
\le \varepsilon.
\]
Next, enumerate the elements of $X$ as \(y_1,y_2,\dots\) and let \(\nu_0\) be the probability measure on \(X\) with \(\nu_0(\{y_n\})=2^{-n}\). Replacing \(\nu_{F,\varepsilon}\) by $m_{F,\varepsilon}:=(1-s)\nu_{F,\varepsilon}+s\nu_0$ for a small \(s=s(F,\varepsilon)\in(0,1)\) with \(2s\max_{f\in F}\|f\|_\infty\le\varepsilon\), we may assume that \(m_{F,\varepsilon}(x)>0\) for every \(x\in X\), while still
\[
\left|\int_R f\,dm_{F,\varepsilon}-\int_R f\,d\mu\right| \le (1-s)\varepsilon+2s\|f\|_\infty\le 2\varepsilon
\qquad\text{for all } f\in F.
\]
Then the net \((m_{F,\varepsilon})_{(F,\varepsilon)\in\mathcal A}\) has the claimed properties.
Finally, if \(R\) is metrizable, then the  weak-\(\ast\) topology on probability measures on \(R\) is metrizable, so the net may be replaced by a sequence.
\end{proof}

\begin{remark}
Clearly, the above proof generalizes verbatim to probability measures $\mu$ on a compact Hausdorff space $S$ with countable dense subset $Y$.
\end{remark}

    \section{Spectral estimates for the DtN operator on infinite weighted graphs} \label{sec:SpecEstInfiniteGraphs}
    Let $(X,m,b)$ be a transient infinite weighted graph and $\mu = \mu_z$ a harmonic measure on $\partial_h X$. The DtN operator $\Lambda \colon \dom(\Lambda) \to L^2(\partial_h X, \mu)$ is self-adjoint and non-negative. Moreover, $\sigma_0(X) := 0$ is a simple eigenvalue of $\Lambda$ with eigenspace $\ker(\Lambda) = \R \cdot \id_{\partial_h X}$. Our main interest lies in the {\em first variational eigenvalue}
    \[
        \sigma_1(X) := \inf \Big \{ \frac{q(f)}{\|f\|^2_{L^2(\partial_hX,\mu)}} | \, f \in \dom(q), \int_{\partial_h X} f \, d\mu = 0 \Big \}.
    \]
    By abstract properties of the trace map $\Tr \colon \dom(Q) \to L^2(\partial_h X, \mu)$ we get the following basic fact.
    \begin{lemma}
    Let $(X,m,b)$ be a transient infinite weighted graph with harmonic measure $\mu_z$. Then $\sigma_1(X) \ge 1/\|\Tr\|^2$, where $\|Tr\|<\infty$ is the operator norm of $\Tr\colon (\dom(Q), \|\cdot\|_z) \to L^2(\partial_hX, \mu_z)$. In particular, $\sigma_1(X) >0$.
    \end{lemma}
    \begin{proof}
    By continuity of $\Tr$ (see ~\eqref{eq:ContinuityTraceMap}) and the properties of $\mu_z$, for $f \in \dom(q)$ we obtain
    \[
        \|f\|_{L^2(\partial_h X)}^2 = \|\Tr(H_f) \|_{L^2(\partial_h X)}^2 \le \|\Tr\|^2 (Q(H_f) + H_f(z)^2) = \|\Tr\|^2 \Big (q(f) + \big ( \int_{\partial_h X} f \, d\mu_z \big )^2 \Big)
    \]
    and the estimate follows.
    \end{proof}

    In the following, we provide estimates for $\sigma_1(X)$.

    \subsection{Cheeger estimates} \label{ss:CheegerInfiniteGraphs} Throughout this section, we assume that $m(X)< \infty$. Fix an intrinsic metric $\varrho \colon X \times X \to [0, \infty)$ for $(X,m,b)$. We define the following (Jammes--)Cheeger constants.
    
    \begin{definition}
    The {\em Cheeger constant} $\alpha(X)$ and {\em Jammes--Cheeger constant} $\beta(X)$ are defined by
    \[
    \alpha(X) := \inf_{\substack{A\subset X\\ 0 < m(A) \le m(X)/2}}\frac{|\partial A|_{\varrho}}{m(A)}, \qquad \beta(X) := \inf_{\substack{A\subset X\\ 0 < m(A) \le m(X)/2\\\mu(\partial_hA)>0}} \frac{|\partial A|_{\varrho}}{\mu(\partial_h A)},
    \]
    where $|\partial A|_{\varrho}$ is given by~\eqref{eq:EdgeBoundary}--\eqref{eq:IntrinsicMetricEdgeMeasure} (i.e., these definitions carry over verbatim to infinite graphs), and $\partial_h A := \overline{A}^R \cap \partial_h X$ with $\overline{A}^R$ denoting the closure of $A$ in the Royden compactification $R$.
    \end{definition}

    We obtain the following Jammes--Cheeger-type estimate.
    
    \begin{theorem} \label{thm:JammesCheeger_infinite}
    Let $(X,m,b)$ be a transient graph of finite measure $m(X)<\infty$ endowed with an intrinsic metric ${\varrho}$ and a harmonic measure $\mu$ on $\partial_h X$. Then
    \[
    \sigma_1(X) \ge \frac{1}{2} \alpha(X) \beta (X).
    \]
    \end{theorem}

    \begin{remark} \label{rem:PhilosophiJammesCheeger} We observe the following:
    \begin{itemize}
    \item [(i)] A closer look at the proof shows that Theorem~\ref{thm:JammesCheeger_infinite} holds more generally for intrinsic symmetric functions $\omega\colon X \times X \to [0, \infty)$ instead of intrinsic metrics (see Section~\ref{ss:DifferentMetrics} for the terminology). In this case, $\alpha(X)$ and $\beta(X)$ are defined using $|\partial A|_\omega = \sum_{xy \in \partial A} b(x,y) \omega(x,y).$
    \item [(ii)] Note that $\alpha(X)$ and $\beta(X)$ depend on the choice of $m$ and $\varrho$, whereas $\sigma_1(X)$ does not. In particular, the requirement $m(X) < \infty$ is not a restriction. Moreover, one may try to optimize the estimate by varying $m$ and $\varrho$. For locally finite graphs
    \[
        m(x) := \sum_{y \sim x} \frac{1}{b(x,y)}
    \]
    has useful properties. Indeed, the weight $\omega(x,y)=\nicefrac{1}{b(x,y)}$, $x \sim y$, and path metric $\varrho_{\nicefrac{1}{b}}$ become intrinsic. Moreover, this simplifies $\alpha(X)$ and $\beta(X)$ since $|\partial A|_\omega = \#(\partial A)$.
    \item [(iii)] Since the values of $\sigma_1(X)$ and $\beta(X)$ depend on the choice of harmonic measure $\mu=\mu_z$, while $\alpha(X)$ does not, this statement also says that the ratio $|\sigma_1(X)/\beta (X)|$ is bounded below by a global constant $\alpha(X)/2$.
    \end{itemize}
    \end{remark}

    In the proof of Theorem~\ref{thm:JammesCheeger_infinite}, we follow the same strategy as for Theorem~\ref{thm:JammesCheeger}.

    \begin{lemma}\label{lem:coarea_infinite}
    Let $g \in  \dom(Q) \cap \ell^\infty(X)$ with $g \ge 0$. For $t > 0$, let $D_t = \{x \in X : g(x) > t\}$. Then,
    \[
    \int_0^\infty \mu(\partial_h D_t) \, dt = \int_{\partial_h X} \mathrm{Tr}\,g \, d\mu.
    \]
    \end{lemma}

   \begin{proof}
    Since $g \in  \dom(Q) \cap \ell^\infty(X)$, it has a continuous extension  $\tilde{g}$ to the Royden compactification $R$. By the definition of the trace map, $\mathrm{Tr}\, g = \tilde{g}|_{\partial_h X}$. Because $X$ is dense in $R$, any open neighborhood of a point $z \in R$ where $\tilde{g}(z) > t$ must intersect $D_t$. Therefore, we have the inclusions
    \[
    \{z \in R \colon \tilde{g}(z) > t\} \subset \overline{D_t}^R \subset \{z \in R \colon \tilde{g}(z) \ge t\}.
    \]
    Intersecting with the harmonic boundary, we obtain
    \[
    \{z \in \partial_h X \colon \mathrm{Tr}\, g(z) > t\} \subset \partial_h D_t \subset \{z \in \partial_h X \colon \mathrm{Tr}\, g(z) \ge t\}.
    \]
    By the layer cake formula for the function $\mathrm{Tr}\, g$ (e.g., \cite[Lemma I.4.1]{G}),
    \[
 \int_{\partial_h X} \mathrm{Tr}\, g(z) \, d\mu(z) = \int_0^\infty \mu(\{z \in \partial_h X \colon \mathrm{Tr}\, g(z) > t\}) \, dt.
    \]
    Since $\mu(\partial_hX) < \infty$, there exist only countably many values $t$ with $\mu(\{z \in \partial_h X \colon \mathrm{Tr}\, g(z) = t\}) > 0$. Thus, the bounding sets of $\partial_h D_t$ have the same measure for almost every $t > 0$, allowing us to substitute $\mu(\partial_h D_t)$ into the integral.
    \end{proof}

    \begin{proof}[Proof of Theorem~\ref{thm:JammesCheeger_infinite}]
    For every function  $\phi\in\mathrm{dom}(q)$ with
    $\int_{\partial_h X}\phi\,d\mu=0$, we must show that
    \begin{equation} \label{eq:ToProveJammesCheegerInfinite}
    Q(H_\phi)\ge \frac12\,\alpha(X)\beta(X)\,\|\phi\|_{L^2(\mu)}^2.
    \end{equation}
    By density of bounded functions in $\dom(q)$, we may assume that $\phi$ is bounded. In this case, the harmonic extension $v := H_\phi\in\mathrm{dom}(Q)$ is bounded as well. We first prove the statement assuming
    \begin{equation} \label{eq:MedianAvoidance}
    m \big (\{x \in X\colon v(x)>0\} \big ) \le \frac{m(X)}{2}\qquad \text{and} \qquad m \big (\{x \in X\colon v(x)<0\} \big) \le \frac{m(X)}{2}.
    \end{equation}
    Write $v=v_+-v_-$, where $v_+=\max\{v,0\}, v_-=-\min\{v,0\}.$ Then $v_+,v_-\in \dom(Q)\cap \ell^\infty(X)$. Consider $v_+$. As for finite graphs (cf.~proof of Theorem~\ref{thm:JammesCheeger}), the intrinsic metric condition gives
    \[
    2\|v_+\|_X^2\,Q(v_+)\ge
    \left(\sum_{xy\in E}\left|v_+^2(x)-v_+^2(y)\right|\,b(x,y){\varrho}(x,y)\right)^2.
    \]
    By the co-area formulae (see Lemma~\ref{lemma:CoArea} and Lemma~\ref{lem:coarea_infinite} applied to $g=v_+^2$, we get
    \[
    \sum_{xy\in E}\left|v_+^2(x)-v_+^2(y)\right|\,b(x,y){\varrho}(x,y)
    =\int_0^\infty |\partial D_t|_{\varrho}\,dt,
    \]
    \[
    \int_0^\infty m(D_t)\,dt=\|v_+\|_X^2,
    \qquad
    \int_0^\infty \mu(\partial_h D_t)\,dt=\|\mathrm{Tr}(v_+)\|_{L^2(\mu)}^2.
    \]
    Note that by our assumption~\eqref{eq:MedianAvoidance}, we have $m(D_t) = m(\{x \in X\colon v_+(x)^2 >t\}) \le m(X)/2$ for $t >0$. Therefore, we can apply the definitions of $\alpha(X)$ and $\beta(X)$ to get
    \[
    \int_0^\infty |\partial D_t|_{\varrho}\,dt
    \ge \alpha(X)\int_0^\infty m(D_t)\,dt,
    \qquad
    \int_0^\infty |\partial D_t|_{\varrho}\,dt
    \ge \beta(X) \int_0^\infty \mu(\partial_h D_t)\,dt
    \]
    and, combined with the above,
    \[
    Q(v_+)\ge \frac12\,\alpha(X) \beta(X) \,\|\mathrm{Tr}(v_+)\|_{L^2(\mu)}^2.
    \]
    The same argument gives
    \[
    Q(v_-)\ge \frac12\,\alpha(X) \beta(X) \,\|\mathrm{Tr}(v_-)\|_{L^2(\mu)}^2.
    \]
    Adding these two inequalities then yields~\eqref{eq:ToProveJammesCheegerInfinite}. Indeed, the added left-hand sides give
    \[
    Q(v_+) + Q(v_-) \le Q(v_+) + Q(v_-) - 2Q(v_+, v_-) \le Q(v) = Q(H_\phi),
    \]
    since $Q(v_+, v_-) \le 0$. On the other hand, the norms on the right-hand sides sum up to
    \[
    \|\mathrm{Tr}(v_+)\|_{L^2(\mu)}^2+\|\mathrm{Tr}(v_-)\|_{L^2(\mu)}^2
     =\|\mathrm{Tr}(v_+)-\mathrm{Tr}(v_-)\|_{L^2(\mu)}^2=  \|\mathrm{Tr}(v)\|_{L^2(\mu)}^2 = \|\phi\|_{L^2(\mu)}^2,
    \]
    where we used $\mathrm{Tr}(v_+)\,\mathrm{Tr}(v_-)=0$ on $\partial_hX$. The latter holds since $v_+ v_- \equiv 0$ on $X$ and $v \in  C(R)$.

    It remains to prove~\eqref{eq:ToProveJammesCheegerInfinite} in case that~\eqref{eq:MedianAvoidance} fails. In this case, we choose a median
    $c\in\mathbb R$ of $v = H_\phi$ with respect to $m$ and consider $\tilde \phi := \phi - c\id_{\partial_h X}$. Its harmonic extension $\tilde v := H_{\tilde \phi} = v-c \id_X$ satisfies ~\eqref{eq:MedianAvoidance}. Using~\eqref{eq:ToProveJammesCheegerInfinite} for $\tilde \phi$ and the fact that $\int_{\partial_h X} \phi \, d\mu = 0$, we get
    \begin{align*}
    \frac{q(\phi)}{\|\phi\|_{L^2(\mu)}^2} = \frac{q(\tilde \phi)}{\|\phi\|_{L^2(\mu)}^2} \ge  \frac{q(\tilde \phi)}{\|\tilde \phi \|_{L^2(\mu)}^2} \ge \frac{1}{2} \alpha(X) \beta(X),
    \end{align*}
    which completes the proof.
\end{proof}

    We define the {\em Escobar--Cheeger constant} as
    \[
    \gamma(X) = \inf_{\substack{A\subset X \\ 0 < \mu(\partial_h A) \le 1/2}} \frac{|\partial A|_{\varrho}}{\mu(\partial_h A)}.
    \]

    In case that the metric space $(X,\varrho)$ is {\em uniformly discrete}, that is, $\inf_{x \neq y} \varrho(x,y) >0 $, we can bound $\sigma_1(X)$ from above by the Escobar--Cheeger constant. 
    \begin{proposition}\label{thm:EscobarCheeger_infinite}
    Let $(X,m,b)$ be a transient infinite weighted graph with $m(X)<\infty$. Set $\varrho_\ast(X) := \inf_{x\sim y} \varrho(x,y)$. Then
    \[
    \sigma_1(X) \le \frac{2\gamma (X)}{{\varrho}_\ast(X)}.
    \]
    \end{proposition}

    \begin{proof} The proof is similar to that of Theorem~\ref{thm:Cheeger_Escobar_finite}, however, we have to proceed more carefully. Take any subset $A \subset X$ such that $0 < \mu(\partial_h A) \le 1/2$ and $|\partial A|_{\varrho} < \infty$. 
    Consider the indicator function $\id_A \in C(X)$. Its energy is given by
    \[
    Q(\id_A) = \sum_{xy \in \partial A} b(x,y)   \le \frac{1}{{\varrho}_\ast(X)} \sum_{xy \in \partial A} b(x,y) {\varrho}(x,y) = \frac{|\partial A|_{\varrho}}{{\varrho}_\ast(X)}
    \]
    and $\id_A \in \dom(Q) \cap \ell^\infty(X)$. Its trace is $\mathrm{Tr}(\id_A) = \id_{\partial_h A}$. Indeed, $\id_A$ extends to $X \cup \partial_h  X$ continuously, so $\id_A \equiv 1$ on $\partial_h A$. On the other hand, if $x \in \partial_h X\setminus \partial_h A$, then there exists an open neighborhood $U \subset R$ of $x$ with $U \cap \overline{A}^R = \varnothing$. Approximating $x$ by points in $U \cap X$, we get that $\id_A(x) = 0$.
    
    Let $c = \mu(\partial_h A)$. Then the function $f = \id_A - c \id_X \in \dom(Q)$ has trace $\phi := \Tr(f) \in \dom(q)$ with $\int_{\partial_h X} \phi \, d\mu  = 0$. Dirichlet's principle (cf. Theorem~\ref{thm:DirichletProblemInfiniteGraphs}) and variational characterization imply
    \[
    \sigma_1(X) \le \frac{Q(H_\phi)}{\|\phi\|_{L^2(\partial_h X, \mu)}^2} \le \frac{Q(f)}{\|\phi\|_{L^2(\partial_h X, \mu)}^2} = \frac{Q(\id_A)}{\|\phi\|_{L^2(\partial_h X, \mu)}^2} \le \frac{|\partial A|_{\varrho}}{{\varrho}_\ast(X) \|\phi\|_{L^2(\partial_h X, \mu)}^2}.
    \]
    On the other hand, one can compute the norm of $\phi$ as $\|\phi\|_{L^2(\partial_h X, \mu)}^2 = (1-\mu(\partial_h A))\mu(\partial_h A)$. Since $\mu(\partial_h A) \le 1/2$, we have $\|\phi\|_{L^2(\partial_h X, \mu)}^2 \ge \mu(\partial_h A)/2$. Using this in the above estimate and taking the infimum over all sets $A$ as above, we obtain the desired bound.
    \end{proof}

    \begin{remark} The analog of the bound in Remark~\ref{rem:EscobarCheegerVariant} for infinite graphs holds as well.
    \end{remark}
    
    \subsection{Estimates in terms of resistance} \label{ss:ResistanceEstimateInfiniteGraphs}
    In this section, we derive analogs of the estimates using resistance in Section~\ref{ss:ResistanceEstimatesFiniteGraphs} for infinite graphs.

    For a general weighted infinite graph $(X,m,b)$, we first extend the resistance $r$ to the Royden compactification $R$ by setting
    \[
    r(\eta,\zeta) := \sup_{f \in \dom(Q) \cap \ell^\infty(X)} \frac{|f(\eta)-f(\zeta)|^2}{Q(f)}, \qquad \zeta, \eta \in R,
    \]
    where $f \in \dom(Q) \cap \ell^\infty(X)$ is extended continuously to $R$.  Lemma~\ref{lem:PropertiesPrelimiaryRoydenAlgebra} (ii) ensures that this extends the resistance $r \colon X \times X \to [0, \infty)$. Note that it may happen that $r(\eta, \zeta) = + \infty$ for points $\zeta, \eta \in R \setminus X$. However, we can control $r(\eta, \zeta)$ by the resistance diameter $\diam_r(X) = \sup_{x,y \in X} r(x,y)$:

    \begin{lemma} \label{lem:TrivialEstimateBoundaryResistance}
        $0 < r(\eta, \zeta) \le \diam_r(X)$ for all $\eta \neq \zeta$, $\eta, \zeta \in R$.
    \end{lemma}
    \begin{proof}
     By density of $X$ in $R$, we may write $\eta = \lim_{n \to \infty} y_n$ and $\zeta = \lim_{n \to \infty} z_n$ for sequences $(y_n)_{n}, (z_n)_n \subset X$. Taking into account that $f \in \dom(Q) \cap \ell^{\infty}(X)$ extends continuously to $R$,
    \[
\frac{|f(\eta)-f(\zeta)|^2}{Q(f)} = \lim_{n \to \infty} \frac{|f(y_n)-f(z_n)|^2}{Q(f)} \le r(y_n, z_n) \le \diam_r(X).
\]
    Since $\dom(Q) \cap \ell^{\infty}(X)$ separates the points of $R$, we have $r(\eta, \zeta) >0$.
    \end{proof}

    The next result is the analog of Theorem~\ref{thm:Perrin} for infinite graphs.
    \begin{theorem}\label{thm:Perrin_infinite}
         Let $(X,m,b)$ be a transient infinite weighted graph with harmonic measure $\mu$. Then
        \begin{equation} \label{eq:LowerResistanceEstimateInfiniteGraphs}
        \sigma_1(X) \ge \frac{1}{p(\partial_h X) \mathrm{diam}_r(\partial_h X)} \ge \frac{4}{\mathrm{diam}_r(\partial_h X)},
        \end{equation}
        where $p(\partial_h X) = \sup_{A \subset \partial_h X \mathrm{measurable}}\mu(A) \mu(\partial_h X \setminus A)$ and $\mathrm{diam}_r(\partial_h X) = \sup_{\eta, \zeta \in \partial_h X} r(\eta, \zeta)$. Thus,
        \[
            \sigma_1(X) \ge \frac{4}{\diam_r(X)}.
        \]
    \end{theorem}
    \begin{proof}
    By density, we only need to bound from below the energy $q(\phi)$ for a function $\phi \in \dom(q)$ with $\int_{\partial_h X} \phi \, d\mu = 0$, $\|\phi\|_{L^2(\mu)} = 1$, and which arises as a trace $\phi = \Tr(u)$ for a harmonic function $u \in \dom(Q) \cap \ell^{\infty}(X)$. Since $u$ extends continuously to $R$, its restriction $\phi = \Tr(u) = u|_{\partial_h X}$ is continuous. By compactness of $\partial_h X$, then $\phi$ attains its maximum $\phi_+$ at some $\xi_+ \in \partial_h X$ and its minimum $\phi_-$ at some $\xi_- \in \partial_h X$.

    The proof then proceeds analogous to that of Theorem~\ref{thm:Perrin}. Namely, following line to line the argument in Lemma~\ref{lem:ResistanceEstimate}, we first derive
    \[
    (\phi_+-\phi_-)^2 \ge \frac{\mu(\partial_h X)}{p(\partial_h X)}.
    \]
    (The argument actually works for a continuous function $f$ on a compact space $Z$ endowed with a finite Borel measure $\nu$ such that $\int_Z f \, d\nu = 0$ and $\int_Z f^2 \, d\nu = 1$.) By the definition of $r$,
    \[
    \mathrm{diam}_r(\partial_h X) \ge r(\xi_+,\xi_-) \ge \frac{(H_\phi(\xi_+)-H_\phi(\xi_-))^2}{Q (H_\phi)} = \frac{(\phi_+-\phi_-)^2}{q (\phi)} \ge \frac{\mu(\partial_h X)}{p(\partial_h X) q(\phi)}.
    \]
    The bounds follow using $\mu(\partial_h X ) = 1$, $p(\partial_h X) \le 1/4$ and Lemma~\ref{lem:TrivialEstimateBoundaryResistance}.
\end{proof}

    \begin{example} \label{ex:InfiniteStarGraphResistanceEstimate}
    Let $X$ be the $n$-star of Example~\ref{rem:alignment_star_graph}, with ends $\xi_1,\dots,\xi_n$ and ray resistances $R_1,\dots,R_n$. Since $X$ is a tree, the resistance between two ends equals $r(\xi_i,\xi_j)=R_i+R_j,\ i\neq j$. Hence the resistance diameter of $\partial_h X = \{\zeta_1, \dots, \zeta_n\}$ is
    \[
    \mathrm{diam}_r(\partial_h X) =\max_{i\neq j}(R_i+R_j).
    \]
    In the symmetric case, $R_i=R$ for all $i$, this simplifies to $\mathrm{diam}_r(\partial_h X)=2R$.
    Since $\sigma_1(X) = n/R$, the lower bound in~\eqref{eq:LowerResistanceEstimateInfiniteGraphs} is sharp precisely for $n=2$, which corresponds to a bi-infinite path graph.
    \end{example}

    To extend Proposition~\ref{prop:UpperResistanceEstimate} to infinite graphs, we define the resistance between two disjoint sets $\varnothing \subsetneq A_1,A_2\subsetneq\partial_h X$ as \[r(A_1,A_2)=\sup\left\{ \frac{4}{Q(u)}\mid u\in \dom(Q)\cap\ell^{\infty}(X),~\Tr(u)|_{A_1}\equiv -1, ~ \Tr(u)|_{A_2}\equiv 1\right\}.\]

    If no function $u \in \dom(Q)\cap\ell^{\infty}(X)$ as above exists, we set $r(A_1, A_2) = \sup \varnothing := 0$.

        \begin{remark} \label{rem:ClopenCondition}

In fact, such a function $u$ exists exactly when $A_1$ and $A_2$ have disjoint closures, $\overline{A_1} \cap \overline{A_2} = \varnothing$. Indeed, if $u$ has the above properties, then its trace is continuous on \(\partial_h X\) and the conditions \(\operatorname{Tr}(u)|_{A_1} \equiv -1\) and \(\operatorname{Tr}(u)|_{A_2} \equiv 1\) force that \(\overline{A_1} \cap \overline{A_2} = \varnothing\). Conversely, assume that $\overline{A_1} \cap \overline{A_2} = \varnothing$. Since $\Tr(\dom(Q) \cap \ell^\infty(X)) \subset C(\partial_h X)$ is dense, there exists $v \in \dom(Q) \cap \ell^\infty(X)$ with $v \le -1$ on $A_1$ and $v \ge 1$ on $A_2$. Then $u:= \max\{\min\{v,1\}, -1\}$ has the required properties.
        \end{remark}

As for finite graphs, we define the \textit{complementary resistance} to be
\[ r_c  (\partial_h X)= \sup_{\substack{\varnothing\subsetneq A\subsetneq \partial_hX\\ A~\text{clopen}}} {\mu(A) \mu(A^c) r(A,A^c)} \]
with $A^c := \partial_h X \setminus A$. We get the following analog of Proposition~\ref{prop:UpperResistanceEstimate}
        
    \begin{proposition}\label{prop:3.15_infinite}
    Let $(X,m,b)$ be a transient infinite weighted graph and $\mu$ a harmonic measure on $\partial_h X$. Then
    \[\sigma_1(X) \le\frac{1}{ r_c  (\partial_h X)}.\] 
    \end{proposition}

    \begin{proof}
    The proof is analogous to that of Proposition~\ref{prop:UpperResistanceEstimate} and we only point out necessary changes. Fix a clopen set $A\subset \partial_h X$ with $0<\mu(A)<1$. By Remark~\ref{rem:ClopenCondition}, there exists $u \in \dom(Q) \cap \ell^\infty(X)$ with $\Tr(u) = \id_A - \id_{A^c} =: \phi$. By Dirichlet's principle (cf. Theorem~\ref{def:royden_decmop} and the results in Section~\ref{ss:TraceMapDtNProblemInfiniteGraphs}), the harmonic extension $v = H_\phi$ belongs to $\dom(Q) \cap \ell^\infty(X)$ and $r(A, A^c) = 4/Q(v)$.

        Following the proof of Proposition~\ref{prop:UpperResistanceEstimate}, we set $w := v - (\int_{\partial_h X} \phi \, d\mu) \id_X \in \dom(Q)\cap\ell^{\infty}(X)$ and get $\sigma_1(X) \le Q(w)/\|w\|_{L^2(\mu)}^2 = 1/(r(A, A^c) \mu(A) \mu(A^c) )$.
    \end{proof}
    The above bound is sharp, see Example~\ref{lem:perrin_for_dTree2} (or also the $n$-star in Example~\ref{ex:InfiniteStarGraphResistanceEstimate} for $n=2)$.


\section{The DtN operator on weighted infinite trees} \label{sec:Trees}

In this section, let $(X, m,b)$ be an infinite tree with a chosen root $o \in X$. Denote by $S_n$, $n \in \N$, the $n$-th combinatorial sphere with respect to $o$, that is, the set of vertices $x \in X$ which are at combinatorial distance $\varrho_{\comb}(o,x) = n$ from the root $o$. We suppose that the weighted tree $(X,m,b)$ is {\em symmetric} in the following sense:
\begin{itemize}
\item [(i)] all vertices $x \in S_k$, $k \in \N$, have the same number $2 \le d_k < \infty$ of children,
\item [(ii)] all vertices $x \in S_k$, $k \in \N$, have the same weight $m(x) = m_k$, and
\item [(iii)] for all $x \in S_k$, $y \in S_{k+1}$ with $x \sim y$, the edges $e = xy$ have the same weight $b(x,y) = b_k$. 
\end{itemize}
For instance, this implies that $\#(S_k) = d_1 \dotsm d_k$, $k \ge 1$. We further assume $\nicefrac{1}{b}$-summability,
\begin{equation} \label{eq:1/b--summableTree}
\sum_{e = xy \in E} \frac{1}{b(x,y)} = \sum_{k=0}^\infty  \frac{d_1 \dotsm d_{k+1}}{b_k} < \infty.
\end{equation}
By Lemma~\ref{lem:RoydenUnderSummability}, the Royden compactification $R$ coincides with the end compactification $ X \cup \partial_e X$ and $\partial_h X = \partial_R X \cong \partial_e X$. Moreover, graph ends $\zeta \in \partial_e X$ correspond bijectively to {\em rays} starting at the root $o$, i.e., infinite paths $(x_k)_{k=0}^\infty$ with $x_0 = o$ and $x_i \neq x_j$ for $i \neq j$. The ray converges to the corresponding graph end in the sense that $\lim_{k \to \infty} x_k = \zeta$ in $R \cong X \cup \partial_e X$. Equivalently, a ray is determined by the sequence of digits $a_k \in \{1, \dots, d_k\}$, $k \ge 1$, obtained by recording, at each level \(k\), which child of \(x_{k-1}\) is chosen. Thus the limits $\zeta\in\partial_h X$ correspond to elements of $\prod_{k=1}^\infty \{1,\dots,d_k\}$. If the branching numbers $d_k$ are equal, \(d_k=d\), this identifies \(\partial_h X\) with the Cantor space \(\{1,\dots,d\}^{\mathbb N}\) (for \(d=p\) prime this is the usual \(p\)-adic digit description of \(\mathbb Z_p\)).

For $x \in X$, let $C_x = \{y \in X| \, y \succeq x \}$ be the {\em cylinder} at $x$. Here, $\preceq$ is the partial order on the rooted tree $X$ with $z \preceq z'$, for $ z,z' \in X$ exactly when $z'$ lies ''above'' $z$ (i.e., the unique path from the root $o$ to $z'$ passes through $z$). We further call $\partial_h C_x = \overline{C_x}^R \cap \partial_h X$ the {\em boundary cylinder} at $x \in X$. Then $\partial_h C_x$ is a clopen set in $\partial_hX$ and corresponds to all rays starting at $o$ and passing $x$.

We equip $\partial_h X$ with the harmonic measure $\mu =\mu_o$ at the root $o$. By symmetry,
\[
\mu(\partial_h C_x ) = \frac{1}{\#(S_k)} = \frac{1}{d_1 \cdot d_2 \dotsm d_k}, \qquad x \in S_k.
\]

\subsection{Spectrum of the DtN operator}
In the following, we compute the spectrum $\sigma(\Lambda)$ for the DtN operator $\Lambda$ in $L^2(\partial_h X, \mu)$. Note that $\sigma(\Lambda)$ is purely discrete by Proposition~\ref{prop:DiscreteSpectrum}.

\smallskip

Let $V_k = \spa\{ \id_{\partial_h C_x}| x \in S_k\}$, $k \in \N$, be the space of functions that are constant on each level-$k$ boundary cylinder $\partial_h C_x$, $x \in S_k$. Note that $\{\partial_h C_x: x\in S_k\}$ is a partition of $\partial_h X$ into non-empty clopen sets and $\dim V_k=\#(S_k)$.

\begin{lemma} The union $\bigcup_k V_k$ is dense in $L^2(\partial_h X,\mu)$.\end{lemma} 

\begin{proof}
By Lemma \ref{lem:RoydenUnderSummability}, $X \cup \partial_h X$ is homeomorphic to the end compactification and its topology is metrizable by $\varrho_{1/b}$. Let $\xi,\eta\in\partial_h C_x$ with $x\in S_k$. Since $X$ is a tree,
\[
\varrho_{\nicefrac{1}{b}} (\xi,\eta) \le \varrho_{\nicefrac{1}{b}}  (\xi,x)+ \varrho_{\nicefrac{1}{b}}  (\eta,x)=2\sum_{j\ge k}\frac1{b_j}=: 2\tau_k.
\]
By (\ref{eq:1/b--summableTree}), we have $\tau_k \le\sum_{j \ge k} d_1 \dotsm  d_{j+1}/b_j<\infty$, so $\tau_k\to0$ as $k \to \infty$. It follows that
$\diam_{\varrho_{\nicefrac{1}{b}}} (\partial_h C_x)\le 2\tau_k\to 0$ uniformly for $x\in S_k$ as $k \to \infty$.

Since $\mu$ is a finite regular Borel measure (Theorem \ref{thm:HarmonicMeasures}), $C(\partial_h X)$ is dense in $L^2(\partial_h X,\mu)$. We will approximate an arbitrary continuous function $\varphi\in C(\partial_h X)$ with step functions. Let $\varepsilon>0$. By compactness, $\varphi$ is uniformly continuous on $\partial_hX$, so there exists $\delta>0$ with $|\varphi(\xi)-\varphi(\eta)|<\varepsilon$ whenever $\varrho_{\nicefrac{1}{b}} (\xi,\eta)<\delta$. Choose $k$ with $2\tau_k<\delta$, pick $\xi_x\in\partial_h C_x$ for each $x\in S_k$, and set
\[
\varphi_k:=\sum_{x\in S_k}\varphi(\xi_x)\, \id_{\partial_h C_x}\in V_k .
\]
Then $\|\varphi-\varphi_k\|_{\partial_h X, \infty}\le\varepsilon$ and
$\|\varphi-\varphi_k\|_{L^2(\mu)}\le\varepsilon$ since $\mu(\partial_h X)=1$. Hence $\bigcup_kV_k$ is dense.
\end{proof}

Define the subspaces $W_k$, $k \in \N$, by $W_0 := V_0 = \R\cdot \id_{\partial_h X}$ and 
\[
W_k = V_k \ominus V_{k-1}, \qquad  k\ge 1.
\]
$W_k$ has dimension $\dim(W_k) = \#(S_k) - \#(S_{k-1}) = d_1  \dotsm d_{k-1} (d_k - 1)$. Moreover, we get the orthogonal decomposition
\begin{equation} \label{eq:OrthogonalDecomposition}
L^2(\partial_h X, \mu) = \bigoplus_{k\ge 0} W_k.
\end{equation}

For $k \in \N$, fix a vertex $x \in S_k$ and a child $y \sim x$, $y \in S_{k+1}$. Consider the resistance between $x$ and $\partial_h C_y$ defined by
\[
 \sup \Big \{ \frac{1}{Q(u)} \colon u \in \dom(Q),\; u(x)=0,\; \Tr(u)|_{\partial_h C_y} \equiv 1 \Big\} =: r_{\br}(k).
\]
Clearly, $r_{\br}(k)$ is independent of $x$ and $y$. We call it the {\em $k$-th branched resistance}.

\begin{lemma} \label{lem:ComputingRBranch}
Assumptions as above, for every $k \in \N$,
\[
r_{\br}(k) = \sum_{i=0}^\infty \frac{1}{d_{k+2} \cdot d_{k+3} \dotsm d_{k+1+i}} \frac{1}{b_{k+i}},
\]
where the summand for $i=0$ is interpreted as $\frac{1}{b_{k}}$.
\end{lemma}
\begin{proof}
We may assume that $k=0$ and that the root $o \in X$ has degree $\deg(o) = d_1 = 1$. The general case reduces to this by considering the subtree $X_{x,y}$ consisting of $C_y$ and the edge $e=xy$, and choosing $x$ as the root of $X_{x,y}$. Indeed, only $X_{x,y}$ matters in the definition of $r_{\br}(k)$. Note also that $\partial_h X = \partial_h C_y$.

By Dirichlet's principle, $1/r_{\br}(0)$ equals the energy of the unique function $f \in \dom(Q)$ which is harmonic on $X \setminus \{o\}$, and satisfies $f(o) = 0$ and $\Tr(f) \equiv 1$ on $\partial_h X$. We first define a function $g \in C(X)$ by setting $g(x) := g_k$ for $x \in S_k$, where $g_k$ is inductively given by $g_0 = 0$ and
\[
g_{k+1} - g_k = \frac{1}{d_2 \cdot d_3 \dotsm d_{k+1}} \frac{b_0}{b_k}, \qquad  k\in \N.
\]
Then $g(o) = 0$ and $g$ is harmonic on $X \setminus \{o\}$. By a straightforward computation, $g$ has energy
\[
Q(g) = \sum_{k=0}^\infty \#(S_k) d_{k+1} b_k (g_{k+1}-g_k)^2 = \sum_{k=0}^\infty \frac{1}{d_2 \dotsm d_{k+1}} \frac{b_0^2}{b_k}.
\]
In particular, $Q(g) < \infty$ by $\nicefrac{1}{b}$-summability. Moreover,
\[
g_\infty := \lim_{k \to \infty} g_{k} = \sum_{k=0}^\infty g_{k+1} - g_{k} = \sum_{k=0}^\infty \frac{1}{d_2 \cdot d_3  \dotsm d_{k+1}} \frac{b_0}{b_k} = \frac{1}{b_0} Q(g)
\]
exists and $\Tr(g) \equiv g_\infty$ on $\partial_h X$. This implies that $f := g /g_\infty$ satisfies $r_{\br}(0) = 1/Q(f)$. Combining the above equations, we can compute $r_{\br}(0)$.
\end{proof}

\begin{theorem} \label{thm:EigenvaluesTree} Let $(X,m,b)$ be a symmetric tree satisfying~\eqref{eq:1/b--summableTree}, endowed with the harmonic measure $\mu = \mu_o$ at the root $o$. The spectrum of $\Lambda$ consists of the simple eigenvalue $s_0 = 0$ with eigenspace $\ker(\Lambda) = \spa\{\id_{\partial_h X}\}$ and the eigenvalues
\[
s_k = \frac{\#(S_k)}{r_{\br}(k-1)} = d_1 d_2 \dotsm d_k \cdot \Big ( \sum_{i=0}^\infty \frac{1}{d_{k+1} \cdot d_{k+2} \dotsm d_{k +i}} \frac{1}{b_{k-1 +i}}\Big)^{-1}, \qquad k \ge 1,
\]
with eigenspace $\ker(\Lambda - s_k) = W_k$ and multiplicity $\dim(W_k) = d_1  \dotsm d_{k-1} (d_k - 1)$. In particular, the decomposition~\eqref{eq:OrthogonalDecomposition} reduces $\Lambda$.
\end{theorem}
\begin{proof} 
The claim about $s_0$ is clear. Fix $k \ge 1$. We prove that all functions $f \in W_k$ are eigenfunctions with eigenvalue $s_k$. Consider a function $f \in W_k$ and write $f$ as $f = \sum_{x \in S_k} a_x \id_{\partial_h C_x}$. The $L^2(\mu)$ norm of \(f\) is
\[
\|f\|_{L^2(\mu)}^2 = \sum_{x\in S_k} \mu(\partial_h C_x) a_x^2 = \frac{1}{\#(S_k)} \sum_{x \in S_k} a_x^2
\]
by symmetry of $\mu$. Moreover, the fact that $f \perp V_{k-1}$ forces the coefficients $a_x$, $x \in S_k$, to satisfy a {zero‑mean condition} for every vertex $y \in S_{k-1}$. Namely, from
\begin{eqnarray*}
    0= (f, \id_{\partial_h C_y})_{L^2(\mu)} = 
    \int_{\partial_h C_y}fd\mu &=& \sum_{\substack{x \in S_k \\ x \sim y}} \int_{\partial_h C_{x}}a_{x}d\mu 
    \\ &=&  \sum_{\substack{x \in S_k \\ x \sim y}} a_{x} \mu(\partial_h C_{x})
\end{eqnarray*}
we get
\(
 \sum_{\substack{x \in S_k, \, x \sim y}} a_{x} = 0.
\)
In addition, for $y \in S_{k-1}$, by symmetry, all boundary cylinders $\partial_h C_{x}$ for children $x$ of the same vertex $y' \in S_{k-1}$ have the same $\mu_y$-mass, that is, $\mu_y(\partial_h C_x) = \mu_y(\partial_h C_{x'})$ if $x, x' \in S_{k}$ have the same parent $y' \in S_{k-1}$. Thus, the harmonic extension at $y \in S_{k-1}$ equals
\begin{align*}
H_f(y) = \int_{\partial_h X} f \, d\mu_y   = \sum_{x \in S_k} \int_{\partial_h C_x} a_x \, d\mu_y = \sum_{\substack{y' \in S_{k-1}}} \sum_{\substack{x \in S_k, \, x \sim y }} a_x \, \mu_y (\partial_h C_x) = 0.
\end{align*}
By harmonicity, \(H_f\) then vanishes automatically on $S_0 \cup S_1 \cup \dots \cup S_{k-1}$.

In order to compute the energy $Q(H_f)$, for two neighbors $x \sim y$ with $x \in S_l$, $y \in S_{l-1}$, denote by $X_{x,y}$ the subtree consisting of the cylinder $C_x$ and the additional edge $e = xy$. Since for $x \in S_{x}$ with parent $y \in S_{k-1}$, the harmonic extension $H_f$ satisfies $H_f(y) = 0$, $\Tr(H_f) \equiv a_x$ on $\partial_h C_x$  and is harmonic on $X_{x,y} \setminus \{y\}$, we get by Dirichlet's principle (cf. also the proof of Lemma~\ref{lem:ComputingRBranch}) that
\[
 \frac{1}{2} \sum_{\substack{u,v \in X_{x,y} \\ u \sim v}} b(u,v) (f(u)-f(v))^2 = \frac{a_x^2}{r_{\br}(k-1)}.
\]
Summing over all possible subtrees $X_{x,y}$,
\[
q(f) = Q(H_f) = \frac{1}{r_{\br}(k-1)} \sum_{x \in S_k} a_x^2 = \frac{\#(S_k)}{r_{\br}(k-1)} \|f\|_{L^2(\mu)}^2.
\]
By polarization identity,
\begin{equation} \label{eq:Polarization}
q(f,g) =  \frac{\#(S_k)}{r_{\br}(k-1)} (f,g)_{L^2(\mu)}, \qquad f,g \in W_k.
\end{equation}
Fix two functions $f \in W_k$ and $g \in W_{k-1}$. Note that, by the above considerations, for two children $x, x' \in S_k$ of the same vertex $y \in S_{k-1}$, the two subtrees $X_{x,y}$ and $X_{x',y}$ can be identified with each other and the rescaled harmonic extensions $H_f/a_x$ and $H_f/a_{x'}$ agree on them. On the other hand, $H_g$ is the same on both subtrees $X_{x,y}$ and $X_{x',y}$ by symmetry. Using the above properties of $H_f$, we get that
\[
q(f,g) = Q(H_f, H_g) = 0.
\]
{A similar argument shows} that $q(f,g) = 0$ for $f \in W_l$ and $g \in W_{l'}$ with $l < l'$. In particular,
\[
q(f,\psi)=s_k(f,\psi)_{L^2(\mu)}
\qquad \forall f\in W_k,\ \forall \psi\in\bigcup_{N \ge 0} V_N.
\]

Next, we extend this identity to $\psi \in \dom(q)$. Equip the form domain $\dom(q)$ with the graph norm $\|h\|_{q,1}^2:=\|h\|_{L^2(\partial_h X,\mu)}^2+q(h)$. Let \(\pi_N\) denote the \(L^2(\partial_h X,\mu)\)-orthogonal projection onto \(V_N\). For \(M>N\), let \(G_{N,M}\) be the finite group of rooted-tree
automorphisms which fix \(S_0\cup\cdots\cup S_N\) pointwise and permute the children
of the vertices in \(S_N\cup\cdots\cup S_{M-1}\). By symmetry, every element of
\(G_{N,M}\) preserves \(b\), \(\mu=\mu_o\), and \(q\). Hence convexity gives
\[q\Big(\frac{1}{\#(G_{N,M})}\sum_{g\in G_{N,M}}g\psi \Big)\le q(\psi).\]

As \(M\to\infty\), these averages converge in \(L^2(\partial_h X,\mu)\) to
\(\pi_N\psi\) (note that the average equals $\psi$ for $\psi \in V_N$, and $ 0$ for $\psi \in W_k$, $N < lk\le M$). Since \(q\) is closed, it is lower semicontinuous, and therefore
\[
q(\pi_N\psi)\le \liminf_{M\to\infty}  q\Big(\frac{1}{\#(G_{N,M})}\sum_{g\in G_{N,M}}g\psi \Big)\le q(\psi).
\]
Thus \(\pi_N\psi\to\psi\) in \(L^2(\partial_h X,\mu)\) with
\(\|\pi_N\psi\|_{q,1}\le \|\psi\|_{q,1}\), so \(
\pi_N\psi\rightharpoonup\psi
\text{ weakly in }(\dom(q),\|\cdot\|_{q,1}).
\)
Now fix \(k\ge 0\) and \(f\in W_k\). The functional
\[
\ell_f(\phi):=q(f,\phi)-s_k(f,\phi)_{L^2(\mu)}
\]
is bounded on \((\dom(q),\|\cdot\|_{q,1})\), and \(\ell_f(\pi_N\psi)=0\) for all
\(N\ge k\). Passing to the weak limit gives \(\ell_f(\psi)=0\), that is,
\[
q(f,\psi)=s_k(f,\psi)_{L^2(\mu)}
\qquad \forall f\in W_k,\ \forall \psi\in\dom(q).
\]

Thus, each $s_k$ is an eigenvalue of $\Lambda$ and all $f  \in W_k$ are eigenfunctions, so the decomposition~\eqref{eq:OrthogonalDecomposition} reduces $\Lambda$. Finally, a straightforward computation gives that $s_k < s_{k+1}$ and $\lim_{k \to \infty} s_k = \infty$, which proves that indeed $\ker(\Lambda-s_k) = W_k$ and $\sigma(\Lambda) = \{0\} \cup \{s_k | k \ge 1\}$.
\end{proof}

For constant branching and exponential weights, we get the following.

\begin{example} \label{ex:FavoriteTree}
Let $(X,m,b)$ be a symmetric tree with constant branching numbers $d_k = d$, $k \ge 1$, and exponential weights
\[
b_k = l^{k+1}, \qquad k \in \N,
\]
where $l > d$. Endow $X$ with the harmonic measure $\mu = \mu_o$ at $o$. Then $\sigma(\Lambda)$ consists of the simple eigenvalue $s_0$ and the eigenvalues
\[
s_k = (dl)^{k-1} (dl-1) 
\]
of multiplicity $d^{k-1}(d-1)$, $k \ge 1$. Indeed, in this case
\[
r_{\br}(k) = \sum_{i=0}^\infty \frac{1}{d^i} \frac{1}{l^{k+i+1}} = \frac{1}{l^{k+1}} \frac{1}{1 - \frac{1}{dl}} = \frac{1}{l^k} \frac{d}{dl-1} 
\]
and $\#(S_k) = d^k$ for $k \in \N$.

Denote by $\sigma_i$, $i \in \N$, the $i$-th eigenvalue of $\Lambda$ when counted with multiplicity. Consider the eigenvalue counting function $N\colon (0, \infty) \to \N$,
\[
N(\lambda):= \#\{i \in \N \colon \sigma_i\le \lambda\}.
\]
Abbreviate $\tau:=dl$. For $\lambda >0$, we get
$$\tau^{k-1}(\tau-1)\le \lambda \Longleftrightarrow k\le\log_\tau \left(\frac{\lambda}{\tau-1}\right)+1.$$
Let $m(\lambda):=\log_\tau(\lambda/(\tau-1))$ and $M(\lambda)=\floor{m(\lambda)}$, so that $s_0,\dots,s_{M(\lambda)+1}$ are precisely the eigenvalues below $\lambda$. Taking into account multiplicities, we get
$$N(\lambda)=1+\sum_{j=0}^{M(\lambda)} (d-1)d^j = d^{M(\lambda)+1}=\tau^{\alpha(M(\lambda)+1)},$$
where $\alpha =\log d/\log \tau= \log d/\log(dl)$. With $\{x\} := x - \lfloor x \rfloor$ and $\theta(\lambda):=\tau^{-\alpha\{m(\lambda)\}} = d^{-\{m(\lambda)\}}$,

$$\tau^{\alpha(M(\lambda)+1)}=\tau^{\alpha m(\lambda)}\tau^{\alpha(1-\{m(\lambda)\})} = \Big(\frac{\lambda}{\tau-1} \Big)^\alpha \tau^{\alpha(1-\{m(\lambda)\})}= \frac{d}{(\tau-1)^\alpha} \theta(\lambda)  \lambda^\alpha.$$
The function $\theta(\lambda)$ has the multiplicative period $\tau$. Indeed,  $m( \tau \lambda) = m(\lambda) +1$, so $\theta  ( \tau \lambda) = \theta (\lambda)$. Altogether, we arrive at
\begin{equation} \label{eq:WeylLawTree}
 N(\lambda)= \frac{d}{(dl-1)^\alpha} \theta(\lambda)  \lambda^\alpha
\end{equation}
and, using the sharp estimate $1/d \le \theta(\lambda) \le 1 $, we get the sharp bounds
\[
\frac{1}{(dl-1)^\alpha} \lambda^\alpha \le  N(\lambda) \le \frac{d}{(dl-1)^\alpha} \lambda^\alpha.
\]
These expressions resemble Weyl's law, however, note that $\lim_{\lambda \to \infty} N(\lambda)/\lambda^\alpha$ does not exist.
\end{example}

\begin{remark}
\label{rem:WeylIndex} One conceptual interpretation of the quantity $\alpha$ in  Example \ref{ex:FavoriteTree} is as follows. By spectral theorem, the form domain of $\Lambda$ is given by
\[
\dom(q) = \dom(\Lambda^\frac{1}{2}) = \Big \{ f \in L^2(\partial_h X, \mu)| \, \sum_{k=0}^\infty s_k \|P_k(f)\|_{L^2(\partial_h X, \mu)}^2 < \infty \Big \},
\]
where $P_k \colon L^2(\partial_h X, \mu) \to W_k $, $k \in \N$, is the orthogonal projection onto the subspace $W_k \subset L^2(\partial_h X)$. By the computation of $s_k$, we see that $f \in L^2(\partial_h X, \mu)$ belongs to $\dom(q)$ exactly when
\[
 \sum_{k = 0}^\infty d^{\frac{k}{\alpha}} \|P_k(f)\|_{L^2(\partial_h X, \mu)}^2 < \infty.
\]
The work~\cite{BMS} treats dyadic trees and defines a trace operator, which coincides with $\Tr$ for the trees with $d=2$ in Example~\ref{ex:FavoriteTree}. For $s >0$ the authors also introduce the approximation space $A^s$, which in our setting can be written as
\[
A^s = \{f \in L^2(\partial_h X) | \, \sum_{k=0}^\infty 2^{2sk} \| P_n(f)\|^2_{L^2(\partial_h X, \mu)} < \infty\},
\]
and prove that $A^s = H^s$ for the Sobolev space of order $s>0$ on $\partial_h X$ \cite[Proposition 9]{BMS}. The latter is defined by identifying the space of ends $\partial_h X$ with $2$-adic integers $\Z_2$ and using Fourier transform on $2$-adic numbers $\Q_2$. Moreover, $A^s$ is an analog of approximation spaces in wavelet analysis~\cite[Definition 3.5.1]{C}. So, if $d = 2$ in Example~\ref{ex:FavoriteTree}, then
\[
\dom(q) =  A^{\frac{1}{2\alpha}} = H^{\frac{1}{2\alpha}},
\]
suggesting that $\frac{1}{2\alpha}$ measures the regularity of functions in the trace space $\dom(q) = \Tr(\dom(Q))$.

In this regard, we mention also the related works~\cite{MSV, FNP}, where several different kinds of trees are considered. In contrast to our work and~\cite{BMS}, a suitable Euclidean domain $\Omega$ (or more general manifold) is used as a boundary for the tree. Also in this setting, the image of the corresponding trace operator coincides with suitable approximation spaces and Sobolev spaces on $\Omega$ (see \cite[Theorem 1.1]{FNP}, \cite[Theorem 4.11]{MSV}, and also~\cite[Remark 3.12]{JKS}).

\end{remark} 

\subsection{Spectral estimates for trees} \label{ss:SpectralEstimatesTrees}
In this section, we apply the spectral estimates from Section~\ref{sec:SpecEstInfiniteGraphs} to trees. We begin with the resistance-based estimates.

\begin{lemma}\label{lem:perrin_for_dTree2}
Let $(X,m,b)$ be a symmetric tree satisfying~\eqref{eq:1/b--summableTree}, endowed with the measure $\mu = \mu_o$. Then the estimate in Proposition~\ref{prop:3.15_infinite} is sharp, that is,
\[
r_c(\partial_h X) = \frac{1}{\sigma_1(X)} = \frac{r_{\br}(0)}{d_1}.
\]
Moreover, $p(\partial_hX) = 1/4$ and $\diam_r(\partial_hX) = 2 \sum_{k=0}^\infty \frac{1}{b_k}$, so the estimate in Theorem~\ref{thm:Perrin_infinite} reads as
\[
\sigma_1(X) \ge \frac{2}{\sum_{k=0}^\infty \frac{1}{b_k}}.
\]
\end{lemma}
\begin{proof} Since $X$ is a tree, we have $r \equiv \varrho_{\nicefrac{1}{b}}$ on $R$. Identify two boundary points $\xi, \eta \in \partial_h X$ with rays $(x_i)_{i \in \N}$ and $(y_i)_{i \in \N}$ starting at $x_0=y_0 = o$. Suppose the last common point $z$ on the rays belongs to the $i$-th combinatorial sphere $S_i$. Then
\[
r(\xi, \eta) = \varrho_{\nicefrac{1}{b}}(\xi, \eta) =  \varrho_{\nicefrac{1}{b}}(\xi, z) + \varrho_{\nicefrac{1}{b}}(\eta, z) = 2 \sum_{k=i}^\infty \frac{1}{b_k},
\]
which allows to calculate $\diam_r(\partial_h X)$.
Finally, $p(\partial_h X) = \sup_{s \in [0,1]} s(1-s )=1/4$. Indeed,
taking $A$ as a suitable union of boundary cylinders $\partial_h C_x$ for $x \in S_k$, we can realize all numbers $\frac{j}{\#(S_k)}$ for $0 \le j \le \#(S_k)$ as $\mu(\partial_h A)$. Since $\#(S_k) \to \infty$ for $k \to \infty$, any number $s \in [0,1]$ can be approximated arbitrarily well by this procedure. This settles the claim about Theorem~\ref{thm:Perrin_infinite}.

Fix a vertex $x \in S_1$ and set $A:= \partial_h C_x$. We will prove that $\mu(A) \mu(A^c) r(A, A^c) = \frac{r_{\br}(0)}{d_1}$, so that Proposition~\ref{prop:3.15_infinite} and Theorem~\ref{thm:EigenvaluesTree} yield the remaining claim. For every $y \in S_1$, consider the subtree $X_{y,o}$ consisting of $C_y$ and the edge $e=yo$. By Dirichlet's principle (see also the proof of Lemma~\ref{lem:ComputingRBranch}), for every $y \in S_1$, there exists a unique function $f_y \in \dom(Q)$ satisfying that $\supp(f_y) \subset X_{y,o}$, $f_y(o) = 0$, $f_y$ is harmonic on $X_{x,o} \setminus \{o\}$ and $\Tr(f_y) = \id_{\partial_h C_y}$. We have $Q(f_y) = \frac{1}{r_{\br}(0)}$ for all $y \in S_1$. Introduce $f := (d_1 -1)f_x - \sum_{y \in S_1\setminus \{x\}} f_y $. By symmetry, $f$ is harmonic on $X$ and also satisfies $\Tr(f) = (d_1-1)\id_{A} - \id_{A^c}$. By Dirichlet's principle and symmetry,
\[
r(A, A^c) = \frac{( (d_1-1) - (-1))^2}{Q(f)} = \frac{d_1^2}{(d_1 - 1)^2Q(f_x) + (d_1-1)Q(f_x)} = \frac{d_1}{(d_1-1)} r_{\br}(0).
\]
On the other hand, $\mu(A) \mu(A^c) = \frac{1}{d_1}\frac{d_1-1}{d_1}$, which gives the claimed result.

\end{proof}
For the tree in Example~\ref{ex:FavoriteTree}, the lower estimate in Theorem~\ref{thm:Perrin_infinite} becomes
\begin{equation} \label{eq:TreeLowerResistanceEstimate}
\sigma_1(X) = s_1 = dl-1  \ge 2(l-1).
\end{equation}
Note that it is asymptotically sharp for $d=2$ and $l \to \infty$.

Calculations of Cheeger-type constants turn out to be difficult in general, so we restrict to the trees in Example~\ref{ex:FavoriteTree}. Recall that $\sigma_1(X)$ is independent of $m$, however, Cheeger constants are not. It will be convenient to choose
\begin{equation} \label{eq:VertexWeightChoiceTree}
m(x) := m_k := {l^{-(k+1)}}{(l+d)} \qquad \text{ for } x \in S_k.
\end{equation}
Then
   \begin{align*}
       m(X) =\sum_{n \ge 0}\sum_{x\in S_n}m(x) = \sum_{n\ge 0}d^n\frac{l+d}{l^{n+1}}=\sum_{n\ge 0}\left(1+\frac{d}{l}\right)\left(\frac{d}{l}\right)^n = \frac{l+d}{l-d}< \infty.
   \end{align*}
   Observe that for a cylinder $C_x$ where $x\in S_n$, $n \ge 1$,
\begin{equation} \label{eq:VertexMeasureCylinder}
m(C_x)= \frac{m(X)}{l^{n}}.
\end{equation}
        We equip $X$ with the path metric $\varrho = \varrho_{\nicefrac{1}{b}}$. Then $\varrho$ is an intrinsic metric and
    \[
    | \partial A|_\varrho = \#(\partial A), \qquad A \subset X.
    \]

\begin{theorem}\label{thm:CheegerJammesTree}
    Let $(X,m,b)$ be a tree as in Example~\ref{ex:FavoriteTree} with $m$ given by~\eqref{eq:VertexWeightChoiceTree} and $\varrho = \varrho_{\nicefrac{1}{b}}$. Then
   \[
    \beta(X) = d.
   \]
\end{theorem}
\begin{proof} Choosing $A = C_x$ for some $x \in S_1$ in the definition of $\beta(X)$, we get
   \[
    \beta(X) \le  \frac{|\partial C_x|_{\varrho}}{\mu(\partial_h C_x)} = d |\partial C_x|_{\varrho} = d.
   \]
    Conversely, we must show $|\partial A|_{\varrho}\ge d\mu(\partial_hA)$ for every $A\subset X$ with $0<m(A)\le m(X)/2$. We may assume $|\partial A|_\varrho<\infty$, since otherwise there is nothing to prove.
    
    We will consider two cases. First, let $A \subset X$ with $o \notin A$. Set
   \[
   A_0 := \{ x \in A :  \, p(x) \notin A\ \},
   \]
   where $p(x)$ denotes the parent of $x \in X$ (i.e., the unique neighbor $y \sim x$ which is closer to the root $o$). We will compare $A$ to $\widetilde A :=\bigcup_{x\in A_0}C_x$.

    For every $x \in A_0$, the edge $(x,p(x))$ belongs to $\partial A$, and these edges are pairwise distinct. Hence
   \[
     |\partial A|_\varrho \ge \#(A_0),
   \]
   and in particular $A_0$ is finite. Since $A\subset\widetilde A$ and the union is finite, $\partial_h A\subset\partial_h\widetilde A=\bigcup_{x\in A_0}\partial_h C_x$. Set $\mathrm{depth}(x) := k$ for $x \in S_k$. As $o\notin A_0$, we have $\mu(\partial_h C_x)=d^{-\mathrm{depth}(x)}\le 1/d$ for all $x \in A_0$, so
    \begin{equation} \label{eq:IsoEstNoRoot}
    \mu(\partial_hA)\le\sum_{x\in A_0}\mu(\partial_h C_x)\le \frac{\#(A_0)}{d}\le\frac{|\partial A|_\varrho}{d}.
    \end{equation}
    
    Let us now consider the case of a subset $A \subset X$ with $o \in A$, $m(A)\le m(X)/2$ and $|\partial A|_{\varrho} < \infty$. We may also suppose that $A$ is connected. Indeed, if not, then let $K$ be the connected component of $A$ containing $o$ and let $A_i$, $i \in I$, be the other components. Since the boundary edges of different components are distinct, $|\partial A|_\varrho=|\partial K|_\varrho+\sum_i|\partial A_i|_\varrho$, and since $|\partial A|_\varrho<\infty$ there are only finitely many components. Consequently $\partial_hA=\partial_hK\cup\bigcup_i\partial_hA_i$ and $\mu(\partial_hA)\le\mu(\partial_hK)+\sum_i\mu(\partial_hA_i)$. As $o\notin A_i$, the first case gives $|\partial A_i|_\varrho\ge d\mu(\partial_hA_i)$. Therefore it suffices to prove $|\partial K|_\varrho\ge d\mu(\partial_hK)$, and $K$ still satisfies $o\in K$, $m(K) \le m(X)/2$ and $|\partial K|_\varrho<\infty$. Replacing $A$ by $K$, we get connectivity.

    Set $A'=A\setminus\{o\}$. Then $A'$ has the same harmonic boundary $\partial_h A=\partial_h A'$. On the other hand, $m(A')<m(A)$ and the size of the boundary changes to
    \[
    |\partial A'|_\varrho=|\partial A|_\varrho-k+(d-k),\]
    where $k$ is the number of boundary edges at the root $o$ (i.e., edges of the form $e= ox$ in $\partial A$). Thus, whenever $k\ge d/2$, the previous argument applied to $A'$ gives $$\frac{|\partial A|_\varrho}{\mu(\partial_hA)}\ge\frac{|\partial A'|_\varrho}{\mu(\partial_h A')}\ge d.$$
    Thus, assume that $k < d/2$.

    \begin{claim}\label{lem:jammescheeger2}
    Set $B_0=\{y\in B: p(y)\in A\}$. Then
    \begin{enumerate}
    \item[(i)] $B=\bigsqcup_{y\in B_0}C_y$ (disjoint union), so the sets $\partial_hC_y$, $y\in B_0$, are pairwise disjoint,
    \item[(ii)] $|\partial A|_\varrho = \#(\partial A) = \#(B_0) < \infty$, and
    \item [(iii)] $\partial_h A\cap\partial_h C_y=\emptyset$ for all $y\in B_0$, hence $\partial_h A\subset \partial_hX\setminus\bigcup_{y\in B_0}\partial_h C_y$.
    \end{enumerate}
    \end{claim}
    \begin{proof}[Proof of Claim~\ref{lem:jammescheeger2}]
        Since $A$ is connected, contains $o$, and $X$ is a tree, $A$ contains the whole path from $o$ to each of its vertices. 
        
        (i) If $z\in B$, let $y$ be the first vertex of $B$ on the path from $o$ to $z$. Then $p(y)\in A$, so $y\in B_0$ and $z\in C_y$. Conversely, if $y\in B$ and $z\in C_y$, then $z\in B$ (otherwise the path from $o$ to $z$, which passes through $y$, would lie in $A$). Thus $B=\bigcup_{y\in B_0}C_y$. If $y, y' \in B_0$, $y \neq y'$, and $y'\in C_y$, then $p(y')\in C_y\subset B$, contradicting $p(y')\in A$. So the elements of $B_0$ are pairwise incomparable w.r.t.~the order $\preceq$, and the cylinders $C_y$, $y\in B_0$, (and hence the sets $\partial_hC_y$) are pairwise disjoint.

        (ii) We already know that $|\partial A|_\varrho = \#(\partial A)< \infty$. To prove the claim, we show that $\partial A$ consists precisely of those edges $e$ of the form $e = xp(x)$, where $x \in B_0$. Clearly, for every $x \in B_0$, the edge $e = xp(x)$ belongs to $\partial A$. Conversely, every edge $e \in \partial A$ can be uniquely written as $x=xp(x)$ with $x$ its upper endpoint (i.e. the vertex further from the root). If $x$ lies in $B$, then its parent $p(x)$ is in $A$ and so, by definition, we have $x \in B_0$. On the other hand, if $x \in A$, then $p(x) \in B$. However, since $A$ contains the path from $x$ to $o$, we also get $p(x)  \in A$, which is a contradiction.

        (iii) Let $y\in B_0$. The function $\mathbf 1_{C_y}$ lies in $\operatorname{dom}(Q)\cap\ell^\infty(X)$ and extends continuously to $R$. It equals $1$ on $C_y$ and $\partial_hC_y$, and $0$ on $A\subset X\setminus C_y$ and $\partial_h A$. Therefore $\partial_hC_y\cap\partial_hA=\emptyset$.
    \end{proof}
Write $B_{\ge 2}:=B_0\cap S_{\ge 2}$, so that $|\partial A|_\varrho = \#B_0= \#(B_0 \cap S_1) +\#B_{\ge 2} =  k+\#B_{\ge 2}$. By Claim~\ref{lem:jammescheeger2},
\[
\mu(\partial_h A)\le 1 - \mu(\bigcup_{y \in B_0} \partial_h C_y) =  1-\sum_{y\in B_0}\mu(\partial_h C_y)
=1-\frac{k}{d}-\sum_{y\in B_{\ge 2}}d^{-\mathrm{depth}(y)},
\]
so
\[
d\mu(\partial_h A)\le d-k-\sum_{y\in B_{\ge 2}}d^{1-\mathrm{depth}(y)}\le d-k.
\]
Hence $|\partial A|_\varrho\ge d\mu(\partial_hA)$ follows once $k+\#B_{\ge 2}\ge d-k$, that is, once
\[
2k+\#B_{\ge 2}\ge d.
\]
 To bound \(\#B_{\ge 2}\), we use the mass constraint \(m(A)\le m(X)/2\). By Claim~\ref{lem:jammescheeger2},
\[
\sum_{y\in B_0}m(C_y)= m(B) = m(X\setminus A)\ge \frac{m(X)}{2}.
\]
For a vertex $x$ with $\mathrm{depth}(x) = n$, we have \(m(C_y)=l^{-n}m(X)\) by~\eqref{eq:VertexMeasureCylinder}. Therefore
\[
\frac{k}{l}+\sum_{y\in B_{\ge 2}}l^{-\mathrm{depth}(y)}\ge \frac12.
\]
Because \(l^{-\mathrm{depth}(y)}\le l^{-2}\) for \(\mathrm{depth}(y)\ge 2\), we obtain
\[
\frac{k}{l}+\frac{\#B_{\ge 2}}{l^2}\ge \frac12, \text{ which is equivalent to } 
\#B_{\ge 2}\ge \frac{l(l-2k)}{2}.
\]
Since \(l>d\) and \(2k<d\) by assumption, this implies the strict lower bound
\[
\#B_{\ge 2}>\frac{d(d-2k)}{2}.
\]
Using additionally that \(d\ge 2\), we obtain
\[
2k+\#B_{\ge 2}> 2k+\frac{d(d-2k)}{2} =d+(d-2)\left(\frac{d}{2}-k\right) \ge d.
\]
This yields the desired inequality if \(k\le d/2\). Combining all cases, we get \(\beta(X)\ge d\).
\end{proof}

\begin{lemma}\label{lem:CheegerTree}
Let $(X,m,b)$ be as in Theorem~\ref{thm:CheegerJammesTree}. Then
    \[\alpha(X) = \frac{l(l-d)}{l+d}=\frac{l}{m(X)}.\]
\end{lemma}
\begin{proof}
For a cylinder $C_x$ with $x \neq o$, the edge boundary $\partial C_x$ consists of one edge (connecting $x$ to its parent). Using a cylinder $C = C_x$ for $x \in S_1$, this together with~\eqref{eq:VertexMeasureCylinder} gives the upper bound
\[
\alpha(X) \le \frac{\#(\partial C)}{m(C)} = \frac{l}{m(X)}.
\]
Fix a subset $A \subset X$ with $o \notin A$. As in the proof of Theorem~\ref{thm:CheegerJammesTree}, set $A_0 = \{ x \in A :  \, p(x) \notin A\}$. Then $\#(\partial A) \ge \#\{(x,p(x))| x \in A_0\} = \#(A_0)$, and $A \subset \bigcup_{x \in A_0} C_x$ with $ o \notin A_0$. This shows that
\[
\frac{|\partial A|_\varrho}{m(A)}\ge\frac{\#(A_0)}{\#(A_0)m(X)/l} =\frac{l}{m(X)}.
\]
For a subset $A \subset X$ with $m(A) \le m(X)/2$ and $o\in A$, consider its complement $A^c=X\setminus A.$ Then $o\not\in A^c$ and $A^c \subsetneq X$. Moreover, $|\partial A|_\varrho=|\partial A^c|_\varrho$ and $m(A^c)=m(X)-m(A)\ge m(X)/2 \ge m(A)$. Using the above inequality for $A^c$ (which works since $o \notin A^c$), we consequently have
\[
        \frac{|\partial A|_\varrho}{m(A)} = \frac{|\partial A^c|_\varrho}{m(A)} \ge \frac{|\partial A^c|_\varrho}{m(A^c)} \ge \frac{l}{m(X)}.
\]
Recalling that $m(X) = (l+d)/(l-d)$, the result follows.
\end{proof}
The Jammes--Cheeger bound in Theorem~\ref{thm:JammesCheeger_infinite} thus reads 
    \begin{equation}  \label{eq:TreeLowerJCEstimate}
    \sigma_1(X) = s_1 = dl -1 \ge\frac{dl(l-d)}{2(l+d)}.
    \end{equation}
None of the lower bounds in~\eqref{eq:TreeLowerResistanceEstimate} and~\eqref{eq:TreeLowerJCEstimate} is in general stronger than the other.{{ Note however that~\eqref{eq:TreeLowerJCEstimate} is not sharp since (recall that $l > d \ge 2$)
\[
\frac{\sigma_1(X)}{\frac{1}{2} \alpha(X) \beta(X)} = \frac{2 \big ( 1- \frac{1}{dl} \big) (l+d)}{l-d} \ge \frac{3}{2} \frac{l+d}{l-d} \ge \frac{3}{2}.
\]

}}

\begin{remark}\label{rem:gammah_neq_0} 
    Similarly, one can show that $\gamma(X) = d$ for $(X,m,b)$ as in Theorem~\ref{thm:CheegerJammesTree}. However, Proposition~\ref{thm:EscobarCheeger_infinite} cannot be applied, since $\varrho_\ast(X)= 0$.
\end{remark}

    \ack{We would like to thank Matthias Keller, Aleksey Kostenko, Kiyan Naderi, and Marcel Schmidt for helpful mathematical discussions. N.~N.~and M.~P.~were supported by the Austrian Science Fund (FWF) [Grant DOI: 10.55776/PAT4632823]. For open access purposes, the authors have applied a CC BY public copyright license to any author-accepted manuscript version arising from this submission.}

\subsection*{AI disclosure}
All mathematical proofs were written by the authors. AI tools (ChatGPT and Claude) were used only for error-checking and to facilitate some tedious computations in examples.

\bibliography{ref}{}

@article{BKW,
 author = {Bauer, Frank and Keller, Matthias and Wojciechowski, Rados{\l}aw K.},
 title = {Cheeger inequalities for unbounded graph {Laplacians}},
 fjournal = {Journal of the European Mathematical Society (JEMS)},
 journal = {J. Eur. Math. Soc. (JEMS)},
 issn = {1435-9855},
 volume = {17},
 number = {2},
 pages = {259--271},
 year = {2015},
 language = {English},
 doi = {10.4171/JEMS/503},
 zbMATH = {6420153},
 Zbl = {1309.05059}
}

@article{BMS,
 author = {Bernicot, Frédéric and Maury, Bertrand and Salort, Delphine},
 title = {A 2-adic approach of the human respiratory tree},
 fjournal = {},
 journal = {Netw. Heterog. Media},
 volume = {5},
 number = {3},
 pages = {405--422},
 year = {2010},}

@book{C,
    author = {Cohen, Albert},
    title = {Numerical analysis of wavelet methods},
    year      = {2003},
    series = {{Studies in Mathematics and its Applications}},
    volume = {32},
    publisher = {{North-Holland Publishing Co.}}
}

@article{CG,
 author = {Colbois, Bruno and Girouard, Alexandre},
 title = {{The spectral gap of graphs and Steklov eigenvalues on surfaces}},
 fjournal = {},
 journal = {Electron. Res. Announc. Math. Sci.},
 volume = {21},
 number = {},
 pages = {19--27},
 year = {2014}
}

@article{CGGS,
 author = {Colbois, Bruno and Girouard, Alexandre and Gordon, Carolyn and Sher, David},
 title = {{Some recent developments on the Steklov eigenvalue problem}},
 fjournal = {},
 journal = {Rev. Mat. Complut.},
 volume = {37},
 number = {},
 pages = {1--161},
 year = {2024}
 }

@article{CGR,
 author = {Colbois, Bruno and Girouard, Alexandre and Raveendran, Binoy},
 title = {{The Steklov spectrum and coarse discretizations of manifolds with boundary}},
 fjournal = {},
 journal = {Pure Appl. Math. Q.},
 volume = {14},
 number = {2},
 pages = {357--392},
 year = {2018}
 }

@book{DS,
 author = {Doyle, Peter G. and Snell, J. Laurie},
 title = {Random walks and electric networks},
 fseries = {The Carus Mathematical Monographs},
 series = {Carus Math. Monogr.},
 volume = {22},
 year = {1984},
 publisher = {Mathematical Association of America, Washington, DC},
 language = {English},
 zbMATH = {3934150},
 Zbl = {0583.60065}
}

@article{E,
 author = {Escobar, Jos{\'e} F.},
 title = {{The geometry of the first non-zero Stekloff eigenvalue}},
 fjournal = {Journal of Functional Analysis},
 journal = {J. Funct. Anal.},
 issn = {0022-1236},
 volume = {150},
 number = {2},
 pages = {544--556},
 year = {1997},
 language = {English},
 doi = {10.1006/jfan.1997.3116},
 zbMATH = {1098596},
 Zbl = {0888.58066}
}

@article{FNP,
 author = {Franceschi, Valentina and Naderi, Kiyan and Pankrashkin, Konstantin},
 title = {{Embedded trace operator for infinite metric trees}},
 fjournal = {Mathematische Nachrichten},
 journal = {Math. Nachr.},
 volume = {298},
 pages = {190--243},
 year = {2024}
 }

@book{G,
  title     = "{B}ounded {A}nalytic {F}unctions",
  author    = "Garnett, John B.",
  year      = 2007,
  publisher = "Springer",
  address   = "Berlin",
}

@article{G11,
	Author = {Georgakopoulos, Agelos},
	Doi = {https://doi.org/10.1016/j.disc.2011.02.012},
	Issn = {0012-365X},
	Journal = {Discrete Math.},
	Number = {15},
	Pages = {1523-1542},
	Title = {Graph topologies induced by edge lengths},
	Url = {https://www.sciencedirect.com/science/article/pii/S0012365X11000604},
	Volume = {311},
	Year = {2011}}

@article{GHKLW,
 author = {Georgakopoulos, Agelos and Haeseler, Sebastian and Keller, Matthias and Lenz, Daniel and Wojciechowski, Rados{\l}aw K.},
 title = {Graphs of finite measure},
 fjournal = {Journal de Math{\'e}matiques Pures et Appliqu{\'e}es. Neuvi{\`e}me S{\'e}rie},
 journal = {J. Math. Pures Appl. (9)},
 issn = {0021-7824},
 volume = {103},
 number = {5},
 pages = {1093--1131},
 year = {2015},
 language = {English},
 doi = {10.1016/j.matpur.2014.10.006},
 zbMATH = {6438808},
 Zbl = {1314.31017}
}

@article{GP,
 author = {Girouard, Alexandre and Polterovich, Iosif},
 title = {{Spectral geometry of the Steklov problem (survey article)}},
 fjournal = {Journal de Math{\'e}matiques Pures et Appliqu{\'e}es. Neuvi{\`e}me S{\'e}rie},
 journal = {J. Spectr. Theory},
 volume = {7},
 number = {52},
 pages = {321--259},
 year = {2017}
}

@article{HH,
 author = {He, Zunwu and Hua, Bobo},
 title = {{Upper bounds for the Steklov eigenvalues on trees}},
 journal = {Calc. Var. Partial Differ. Equ.},
 volume = {103},
 number = {3},
 pages = {\,article~101},
 year = {2022},
}

@article{HanHua,
 author = {Han, Wen and Hua, Bobo},
 title = {{Steklov eigenvalue problem on subgraphs of integer lattices}},
 journal = {Comm. Anal. Geom.},
 volume = {31},
 number = {2},
 pages = {343--366},
 year = {2023},
}

@article{HM,
 author = {Asma Hassannezhad and Laurent Miclo},
 title = {Higher order {C}heeger inequalities for {S}teklov eigenvalues},
 fjournal = {Annales Scientifiques de l'École Normale Supérieure},
 journal = {Annales Scientifiques de l'ÉNS},
 issn = {},
 volume = {53},
 number = {1},
 pages = {43--88},
 note = {},
 year = {2020},
 language = {English},
 doi = {},
 zbMATH = {},
 Zbl = {}
}

@article{HHW,
 author = {Hua, Bobo and Huang, Yan and Wang, Zuoqin},
 title = {First eigenvalue estimates of {Dirichlet}-to-{Neumann} operators on graphs},
 journal = {Calc. Var. Partial Differ. Equ.},
 volume = {56},
 number = {6},
pages = {\,article~178},
 year = {2017},
}

@article{HHW2,
 author = {Hua, Bobo and Huang, Yan and Wang, Zuoqin},
 title = {{Cheeger estimates of Dirichlet-to-Neumann operators on infinite subgraphs of graphs}},
volume = {12},
 number = {3},
 journal = {J. Spectr. Theory},
 pages = {1079--1108},
 year = {2022},
}

@misc{HKLMP,
      title={{A generalized {C}heeger inequality and the {S}teklov {P}roblem on finite graphs}}, 
      author={Hua, Bobo and Kamtue, Supanat and Liu, Shiping and Münch, Florentin and Peyerimhoff, Norbert},
      year={2025},
      howpublished = {Preprint, {arXiv}:2509.05667}
      }

@misc{HMW,
 author = {Hua, Bobo and M{\"u}nch, Florentin and Wang, Tao},
 title = {Cheeger type inequalities associated with isocapacitary constants on graphs},
 year = {2024},
 howpublished = {Preprint, {arXiv}:2406.12583},
 arXiv = {arXiv:2406.12583}
}

@article{J,
 author = {Jammes, Pierre},
 title = {A {Cheeger} inequality for the {Steklov} spectrum},
 fjournal = {Annales de l'Institut Fourier},
 journal = {Ann. Inst. Fourier},
 issn = {0373-0956},
 volume = {65},
 number = {3},
 pages = {1381--1385},
 year = {2015},
 language = {French},
 doi = {10.5802/aif.2960},
 zbMATH = {6497267},
 Zbl = {1346.58011}
}

@article{JKS,
 author = {Joly, Patrick and Kachanovska, Maryna and Semin, Adrien},
 title = {{Wave propagation in fractal trees. Mathematical and
Numerical Issues}},
 journal = {Netw. Heterog. Media},
 volume = {14},
 number = {2},
 pages = {2019},
 year = {205--264}
 }

@book{JP,
author = {Jorgensen, Palle E. T. and Pearse, Erin P. J.},
title = {Operator Theory and Analysis of Infinite Networks},
publisher = {WORLD SCIENTIFIC},
year = {2023},
doi = {10.1142/13120},
address = {},
edition   = {},
URL = {https://www.worldscientific.com/doi/abs/10.1142/13120},
eprint = {https://www.worldscientific.com/doi/pdf/10.1142/13120}
}

@incollection{K15,
 author = {Keller, Matthias},
 title = {{ Intrinsic metrics on graphs: A survey}},
 booktitle = {Mathematical technology of networks},
 series = {Springer Proc. Math. Stat.},
 volume = {128},
 pages = {81--119},
 year = {2015},
 publisher = {Springer, Cham},
}

@article{KY,
    author = {Kayano, Takashi and Yamasaki, Maretsugu},
    title = {Some {P}roperties of {R}oyden {B}oundary of an {I}nfinite {N}etwork},
    journal = {Mem. Fac. Sci. Shimane Univ.},
    year = {1988},
    volume = {22},
     pages = {11--19}
}

@article{KL12,
 author = {Keller, Matthias and Lenz, Daniel},
 title = {{Dirichlet forms and stochastic completeness of graphs and subgraphs}},
 journal = {J. Reine Angew. Math.},
 volume = {666},
 pages = {189--223},
 year = {2012}
}

@article{KLSS,
 author = {Keller, Matthias and Lenz, Daniel and Schmidt, Marcel and Schwarz, Michael},
 title = {Boundary representation of {Dirichlet} forms on discrete spaces},
 fjournal = {Journal de Math{\'e}matiques Pures et Appliqu{\'e}es. Neuvi{\`e}me S{\'e}rie},
 journal = {J. Math. Pures Appl.},
 volume = {126},
 pages = {109--143},
 year = {2019},
 language = {English},
 doi = {10.1016/j.matpur.2018.10.005},
 zbMATH = {7059362},
 Zbl = {1418.31013}
}

@article{KLSW,
 author = {Keller, Matthias and Lenz, Daniel and Schmidt, Marcel and Wojciechowski, Rados{\l}aw K.},
 title = {Note on uniformly transient graphs},
 fjournal = {Revista Matemática Iberoamericana},
 journal = {Rev. Mat. Iberoam.},
 volume = {33},
 number = {3},
 pages = {831--860},
 year = {2017},
 language = {English},
 doi = {10.4171/rmi/957}
}

@book{KLW,
 author = {Keller, Matthias and Lenz, Daniel and Wojciechowski, Rados{\l}aw K.},
 title = {Graphs and discrete {Dirichlet} spaces},
 fseries = {Grundlehren der Mathematischen Wissenschaften},
 series = {Grundlehren Math. Wiss.},
 issn = {0072-7830},
 volume = {358},
 isbn = {978-3-030-81458-8; 978-3-030-81459-5},
 year = {2021},
 publisher = {Cham: Springer},
 language = {English},
 doi = {10.1007/978-3-030-81459-5},
 zbMATH = {7414798},
 Zbl = {1487.05003}
}

@book{K,
 author = {Kigami, Jun},
 title = {Analysis on fractals},
 edition = {Paperback reprint of the hardback 2001},
 isbn = {978-0-521-05711-0},
 year = {2008},
 publisher = {Cambridge: Cambridge University Press},
 language = {English},
 zbMATH = {5321044},
 Zbl = {1143.28005}
}

@incollection{LP,
 author = {Lamberti, Pier Domenico and Provenzano, Luigi},
 title = {{Viewing the Steklov Eigenvalues of the Laplace Operator as Critical Neumann Eigenvalues}},
 booktitle = {{Current Trends in Analysis and Its Applications}},
series = {Trends in Mathematics},
 pages = {171--178},
 year = {2015},
 publisher = {Birkhäuser, Cham.},
 language = {English},
}

@incollection{LS,
 author = {Lenz, Daniel and Stollmann, Peter},
 title = {{Universal lower bounds for Laplacians on weighted graphs}},
 booktitle = {{Analysis and geometry on graphs and manifolds}},
series = {London Mathematical Society lecture note series},
 pages = {156--171},
 volume = {461},
 year = {2020},
 publisher = {Cambridge University Press},
 language = {English},
}

@misc{LSS,
      title={{Metric Poincaré type inequalities and lower bounds on the infimum of the spectrum for graphs}}, 
      author={Lenz, Daniel and Schmidt, Marcel and Stollmann, Peter},
      year={2026},
      howpublished = {Preprint, {arXiv}:1801.09279}
      }

@article{LinZhao,
 author = {Lin, Huiqiu and Zhao, Da},
 title = {{Maximize the Steklov eigenvalue of trees}},
 journal = {Bull. Lond. Math. Soc.},
 volume = {57},
 number = {12},
 pages = {4149--4162},
 year = {2025} 
 }

@article{LinZhao2,
 author = {Lin, Huiqiu and Zhao, Da},
 title = {{The first Steklov eigenvalue of planar graphs and beyond}},
 journal = {J. Lond. Math. Soc.},
 volume = {112},
 number = {1},
 pages = {\,article~e70238},
 year = {2025} 
 }

@article{MSV,
 author = {Maury, Bertrand and Salort, Delphine and Vannier, Christine},
 title = {{Trace theorems for trees and applications to human lungs}},
 journal = {Netw. Heterog. Media},
 volume = {4},
 number = {3},
 pages = {469--500},
 year = {2009} 
 }

@article{Mazya2,
 author = {Maz’ya, Vladimir},
 title = {{The negative spectrum of the higher-dimensional Schrödinger operator}},
volume = {3},
 journal = {Sov. Math. Dokl.},
 pages = {808--810},
 year = {1962},
}

@incollection{Mazya,
 author = {Maz’ya, Vladimir},
 title = {{Integral and isocapacitary inequalities}},
 booktitle = {{Linear and complex analysis}},
series = {Amer. Math. Soc. Transl. Ser. 2},
 pages = {85--107},
 year = {2009},
 volume = {226},
 publisher = {Amer. Math. Soc., Providence, RI},
 language = {English},
}

@article{MY,
 author = {Murakami, Atsushi and Yamasaki, Maretsugu},
 title = {{An introduction of Kuramochi boundary of an infinite network}},
volume = {30},
 journal = {Mem. Fac. Sci. Eng. Shimane Univ. Ser. B Math. Sci.},
 pages = {57--89},
 year = {1997},
}

@article{NN,
 author = {Naderi, Kiyan and Nicolussi, Noema},
 title = {Optimal eigenvalues on a metric graph with densities},
volume = {114},
 number = {4},
 journal = {J. London Math. Soc.},
 pages = {\,article~e70714},
 year = {2026},
}

@article{P,
 author = {Perrin, H{\'e}l{\`e}ne},
 title = {Lower bounds for the first eigenvalue of the {Steklov} problem on graphs},
 journal = {Calc. Var. Partial Differ. Equ.},
 issn = {0944-2669},
 volume = {58},
 number = {2},
 pages = {\,article~67},
 year = {2019},
 language = {English},
 doi = {10.1007/s00526-019-1516-1},
 zbMATH = {7041543},
 Zbl = {1407.05153}
}

@article{P2,
 author = {Perrin, H{\'e}l{\`e}ne},
 title = {{Isoperimetric upper bound for the first eigenvalue of discrete Steklov problems}},
 journal = {J. Geom. Anal.},
 volume = {31},
 number = {8},
 pages = {8144--8155},
 year = {2021},
}

@article{Pos,
 author = {Posilicano, Andrea},
 title = {Markovian extensions of symmetric second order elliptic diﬀerential operators},
 journal = {Math. Nachr.},
 volume = {287},
 number = {16},
 pages = {1848--1885},
 year = {2014},
}

@article{R53,
    author = {Royden, Halsey L.},
    title = {On the ideal boundary of a {R}iemann surface},
    journal = {Annals of Mathematics studies},
    year = {1953},
    volume = {30},
     pages = {107--109}
}

@article{SY,
    author = {Shi, Yongjie and Yu, Chengjie},
    title = {{A Lichnerowicz-type estimate for Steklov eigenvalues on graphs and its rigidity}},
    journal = {Calc. Var. Partial Differ. Equ.},
    year = {2022},
    volume = {61},
     pages = {\,article 98}
}

@book{S94,
 author = {Soardi, Paolo},
 title = {Potential Theory on Infinite Networks},
 fseries = {Lecture Notes in Mathematics},
 series = {Lecture Notes in Math.},
 volume = {1590},
 year = {1994},
 publisher = {Springer Berlin, Heidelberg},
}

@article{St94,
 author = {Stollmann, Peter},
 title = {Scattering by obstacles of finite capacity},
 journal = {J. Funct. Anal.},
 volume = {121},
 number = {2},
 pages = {416--425},
 year = {1994},
 doi = {10.1007/s12220-023-01208-x},
}

@article{T1,
 author = {Tschanz, L{\'e}onard},
 title = {The {Steklov} problem on triangle-tiling graphs in the hyperbolic plane},
 fjournal = {The Journal of Geometric Analysis},
 journal = {J. Geom. Anal.},
 issn = {1050-6926},
 volume = {33},
 number = {5},
 pages = {\,article 161},
 year = {2023},
 }

@article{T2,
 author = {Tschanz, L{\'e}onard},
 title = {{Upper bounds for Steklov eigenvalues of subgraphs of polynomial
growth Cayley graphs}},
 journal = {Ann. Global Anal. Geom.},
 volume = {61},
 number = {1},
 pages = {37--55},
 year = {2022},
}

@book{W,
 author = {Woess, Wolfgang},
 title = {Random walks on infinite graphs and groups},
 fseries = {Cambridge Tracts in Mathematics},
 series = {Cambridge Tracts in Math.},
 volume = {138},
 year = {2000},
 publisher = {Cambridge University Press, Cambridge},
}

@article{Y87,
    author = {Yamasaki, Maretsugu},
    title = {{Discrete Dirichlet potentials on an infinite network}},
    journal = {R.I.M.S Kokyuroku},
    year = {1987},
    volume = {610},
     pages = {51--66}
}

\end{document}